\pdfoutput=1
\documentclass[onefignum,onetabnum,onealgnum]{siamart251216}

\usepackage{amsfonts}
\usepackage{amssymb}
\usepackage{graphicx}
\usepackage{epstopdf}
\usepackage{booktabs}
\usepackage{placeins}
\usepackage{algorithmic}

\usepackage{xspace}
\usepackage{tikz}
\usetikzlibrary{arrows.meta,positioning,calc,backgrounds,shapes.geometric,decorations.pathreplacing}
\ifpdf
  \DeclareGraphicsExtensions{.eps,.pdf,.png,.jpg}
\else
  \DeclareGraphicsExtensions{.eps}
\fi

\newsiamremark{remark}{Remark}
\newsiamremark{example}{Example}
\crefname{remark}{Remark}{Remarks}
\crefname{example}{Example}{Examples}
\theoremstyle{plain}
\theoremheaderfont{\normalfont\sc}
\theorembodyfont{\normalfont}
\theoremseparator{.}
\theoremsymbol{}
\newtheorem{assumption}{Assumption}[section]
\crefname{assumption}{Assumption}{Assumptions}
\Crefname{assumption}{Assumption}{Assumptions}
\Crefname{ALC@unique}{Line}{Lines}

\newcommand{\RelErr}{\ensuremath{\mathrm{RelErr}}\xspace}
\newcommand{\Tcore}{\ensuremath{T_{\mathrm{core}}}\xspace}
\newcommand{\HBM}{\ensuremath{\mathrm{HBM}}\xspace}
\newcommand{\AI}{\ensuremath{\mathrm{AI}}\xspace}

\newcommand{\ip}[2]{\langle #1,#2\rangle}
\DeclareMathOperator{\tr}{tr}
\DeclareMathOperator{\rank}{rank}
\DeclareMathOperator{\diag}{diag}
\DeclareMathOperator{\ch}{ch}
\DeclareMathOperator{\RN}{RN}
\newcommand{\Real}{\operatorname{Re}}
\newcommand{\TT}{\mathcal{T}}
\newcommand{\RR}{\mathcal{R}}
\newcommand{\PP}{\mathcal{P}}
\newcommand{\II}{\mathcal{I}}
\newcommand{\EE}{\mathcal{E}}
\newcommand{\CC}{\mathcal{C}}
\newcommand{\iu}{\mathrm{i}}
\newcommand{\Qp}{Q_{\mathrm{p}}}
\newcommand{\Rp}{R_{\mathrm{p}}}
\newcommand{\Broot}{B_{\mathrm{root}}}
\newcommand{\Dobs}{D_{\mathrm{obs}}}
\newcommand{\qcrit}{q_{\mathrm{crit}}}
\newcommand{\PORTER}{PORTER\xspace}
\newcommand{\STExp}{ST-Exp\xspace}

\headers{Reverse differentiation on port-preserving trees}{D. Wu}

\title{Reverse-Mode Differentiation through Port-Preserving Elimination Trees for Multi-Experiment Inverse Problems}

\author{Dalong Wu\thanks{School of Mathematical Sciences, Shanghai Jiao Tong University, Shanghai, China (\email{dalongwu@sjtu.edu.cn}).}}

\ifpdf
\hypersetup{
  pdftitle={Reverse-Mode Differentiation through Port-Preserving Elimination Trees for Multi-Experiment Inverse Problems},
  pdfauthor={D. Wu}
}
\fi

\begin{document}

\maketitle

\begin{abstract}
Frequency-domain ultrasound and electrical impedance tomography require the gradient of a misfit summed over many experiments at each iteration, yet standard adjoint methods form forward and adjoint volume fields per experiment.
Because sources and receivers occupy only a few grid unknowns, the ports, measurements depend on the medium solely through the port Schur complement.
We present PORTER, which reduces interior unknowns to the ports along a nested-dissection tree and propagates a port-sized seed down that tree.
Contracting the experiment outer products once at the root avoids volume fields and removes the experiment count from dense front work.
We prove exact equivalence to the discrete adjoint, model where to take the experiment sum, and derive rounding bounds motivating selective factor routing through about 1\% of fronts at about 4\% extra core solver time.
On 512-source clinical ultrasound (801-by-801 grid, 180 updates), PORTER runs 19.7 times faster in core time than a GPU sparse direct adjoint, finishing in about 25~s on an A100 versus 43~min for public block-LU code.
On simulated cases, raising sources eightfold (128 to 1024) adds only 1.4\% to core time and widens the speedup over the direct adjoint from 4.8 to 32.7 times; impedance tomography runs up to 2.2 times faster.
Port-preserving tree differentiation thus offers a practical exact-gradient solver for two-dimensional multi-experiment inversion.
\end{abstract}



\section{Introduction}
\label{sec:intro}

Frequency-domain ultrasound computed tomography (USCT) and electrical impedance tomography (EIT) repeatedly update a discretized medium and require, at every iterate, the gradient of a misfit summed over many experiments, one per transmitter or current pattern \cite{Pratt1999,VirieuxOperto2009,Ali2024}.
A single numerical factorization can serve all sources at a fixed iterate, yet every medium update demands a fresh factorization.
More fundamentally, the standard adjoint-state method \cite{Plessix2006} exhibits a sharp structural mismatch: both sources and receivers lie on a small set of ports ($m\ll N$), and the optimization requires only a single gradient vector summed over all $n_s$ experiments, yet the adjoint pass materializes $2n_s$ full-domain forward and adjoint volume fields and contracts them against operator derivatives.
Volume storage and memory traffic therefore grow as $O(n_sN)$, spending most of the runtime in low-arithmetic-intensity, traffic-bound triangular solves and contractions that underutilize the dense floating-point throughput of modern GPUs.
In clinical ring-array USCT---180 updates on an $801\times801$ grid with 512 sources \cite{Ali2024}---this overhead is severe: the public block-LU implementation of \cite{Ali2024}, for instance, takes about 43 minutes for one inversion on an A100 GPU (\cref{sec:usct}).

Existing acceleration strategies fall into three groups.
First, structured and parallel sparse direct solvers, including block low-rank \cite{AmestoyBLR2015,Amestoy2016}, hierarchically semiseparable \cite{Xia2009,WangdeHoopXia2011}, SlabLU \cite{YesypenkoMartinsson2024}, and block-LU \cite{Ali2024} methods, accelerate factorization and multi-right-hand-side solves, yet still assemble gradients from per-source volume fields \cite{Plessix2006,VirieuxOperto2009}.
Second, source encoding \cite{Krebs2009} and source--receiver compression \cite{Habashy2011} reduce the effective experiment count, but yield approximate gradients subject to crosstalk or truncation rather than the exact gradient of the full misfit.
Third, structure-exploiting and differentiation methods address individual pieces of this bottleneck.
Static condensation \cite{Guyan1965} and hierarchical Poincar\'e--Steklov solvers \cite{GillmanMartinsson2013} eliminate interiors for forward boundary maps without differentiating through the tree, whereas selected inversion \cite{Takahashi1973,ErismanTinney1975,LinSelInv2011,LinSISC2011,Amestoy2015,JacquelinLinYang2018} sweeps down elimination factors to recover entries of $A^{-1}$ without a multi-experiment dimension or nonsymmetric adjoint seeding.
Reverse-mode linear-algebra rules and implicit differentiation \cite{Giles2008,GriewankWalther2008,Blondel2022} treat each linear solve as a black-box primitive and thus still form full-grid adjoint fields, while augmented partial factorization (APF) \cite{LinWangHsu2022,LiLinHsu2024} contracts batched gradients over small design subregions but requires repeated partial factorizations for full-volume parameters.
Exact multi-experiment differentiation directly through a port-preserving elimination tree without forming volume fields remains unaddressed.

Because sources and receivers lie exclusively on the ports, the measurements depend on the medium only through the port Schur complement.
We present \PORTER (Port-Response Elimination and Reverse Differentiation), which eliminates interior unknowns to the ports along a nested-dissection tree and differentiates back down the same tree using the saved elimination transfers.
At the root, each experiment contributes one rank-one port outer product; summing all $n_s$ outer products once into a single $m\times m$ port seed turns the downward sweep into a port-seeded, nonsymmetric counterpart to selected inversion that acts directly on owned matrix blocks---including off-diagonal entries---without forming forward or adjoint volume fields.
Crucially, summing the experiments at the root (\PORTER) or carrying all $n_s$ factor columns down the same tree to sum at readout---our natural control, same-tree expansion (\STExp)---produces the exact same gradient in exact arithmetic.
This algebraic equivalence isolates the two governing questions of the paper: computational cost, namely when root contraction outperforms carrying factors on dense fronts and GPU hardware, and floating-point accuracy, namely how to protect high-amplification fronts by delaying contraction across an adaptive ancestor closure before resuming dense propagation below its exits.

The paper makes four contributions.
\begin{enumerate}
\item \emph{Exact reverse differentiation on the elimination tree.}
Under explicit structural assumptions, the reverse sweep returns the exact discrete adjoint gradient and its Born dual, and contracting experiments at the root or carrying them as factors yields identical exact results (\cref{thm:exact}).
Independent solvers confirm the gradients to $4.12\times10^{-13}$ on strict test states (\cref{sec:agreement}), while high-frequency stress tests map the forward-elimination stability boundary (\cref{sec:limits}).
\item \emph{Where to sum the experiments.}
Root contraction removes $n_s$ from every dense front operation (\cref{thm:work}), and a fixed-closure model gives the arithmetic crossover with \STExp (\cref{prop:switch}).
On an $801^2$ ultrasound state, GPU kernel tiling and Tensor-core throughput shift the measured crossover from 266 down to 16--64 sources (\cref{rem:gemm} and \cref{sec:crossover}).
\item \emph{Selective factor routing.}
Rounding bounds with a binary64 sharpness example characterize when early contraction loses accuracy (\cref{thm:round,ex:binary64}), while a $\tau$-invariance corollary separates reverse-sweep rounding from forward-elimination errors (\cref{cor:floor}).
Routing factors through about 1\% of fronts on high-frequency states lowers reverse-sweep rounding error to near $10^{-9}$ at 4.2\% warm core overhead in complete inversions (\cref{sec:closure-exp}).
\item \emph{Complete inversions for two PDEs.}
On the 512-source clinical USCT benchmark \cite{Ali2024}, \PORTER cuts 180-update core time from 333~s for a GPU sparse direct adjoint to 16.9~s on A100 (9.29~s on H100)---a 19.7-fold speedup, of which 2.4 comes from root contraction---while raising simulated sources eightfold (128 to 1024) adds only 1.4\% to core time and widens the speedup from 4.8 to 32.7 times (\cref{sec:usct}).
On complete-electrode EIT ($\le63$ experiments), port-preserving tree elimination runs up to 2.2 times faster in loop time than a sparse Cholesky adjoint (\cref{sec:eit}).
\end{enumerate}

\Cref{sec:problem,sec:tree} formulate the model problems and derive the elimination, reverse, and Born tree passes, \cref{sec:cost,sec:risk} analyze cost and floating-point rounding, and \cref{sec:experiments,sec:conclusions} report the numerical experiments and conclusions.
Bit-exact rounding verifications, finite-change localization, general tree dynamic programming, two-level memory communication bounds, forward/reverse defect splitting, and extended experimental tables appear in the supplementary materials.

\section{Multi-experiment port measurements and their gradients}
\label{sec:problem}

\subsection{Discrete model, ports, and elimination tree}
\label{sec:ports}
\label{sec:tree-setup}

We consider the invertible matrix $A(\theta)\in\mathbb{C}^{N\times N}$ of a discretized PDE at a fixed frequency, where $\theta\in\mathbb{R}^{n_\theta}$ collects real material parameters; $A$ need not be symmetric, Hermitian, or reciprocal.
The source matrix $Q\in\mathbb{C}^{N\times n_s}$ holds one excitation per experiment and the sampling matrix $R\in\mathbb{C}^{n_r\times N}$ one readout channel per row, so that $RA^{-1}Q\in\mathbb{C}^{n_r\times n_s}$ collects all measurements.
The ports form a set $\PP$ of $m$ distinct unknowns, possibly inside the grid, and the remaining unknowns form the interior set $\II$; a channel may use several ports, and several channels may share one.

A nested-dissection ordering \cite{George1973} eliminates $\II$ along a rooted tree $\TT$, as in multifrontal methods \cite{DuffReid1983,Liu1992}, assigning subdomain interiors to leaves and separating lines to interior nodes.
Node $v\in\TT$ eliminates a set $\EE_v$ of $e_v$ interior unknowns, the sets $\EE_v$ partition $\II$, and no port is eliminated.
Let $\II_v$ be the union of $\EE_w$ over the subtree of $v$, and let $\ch(v)$ be the children of $v$.
The retained set $\CC_v$ of a nonroot node holds the $c_v$ unknowns outside $\II_v$ coupled to $\II_v$ in the symmetrized graph of $A$ ($A_{kl}\neq0$ or $A_{lk}\neq0$), namely ancestor separators and ports, and $\CC_{\mathrm{root}}=\PP$ ($c_{\mathrm{root}}=m$).
Each structurally nonzero entry of $A$ is assigned to one node, its owner.

\begin{assumption}[Ports, elimination tree, and ownership]
\label{asm:structure}
\label{asm:pivots}
\renewcommand{\theenumi}{(\roman{enumi})}%
\renewcommand{\labelenumi}{\theenumi}%
\expandafter\def\csname p@enumi\endcsname{\theassumption}%
\begin{enumerate}
\item The matrix $A$ does not couple unknowns that belong to the subtrees of two different children of the same node.
\item For every $v\in\TT$, the principal submatrix $A_{\II_v\II_v}$ is invertible.
\item Pivots for the unknowns in $\EE_v$ are chosen within $\EE_v$, so that no unknown is delayed to an ancestor.
\item\label[assumption]{asm:ports} The set $\PP$ contains the support of every column of $Q$ and of every row of $R$.
\item\label[assumption]{asm:ownership} An entry $(k,l)$ with at least one interior index is owned by the node at which the first of $k$ and $l$ is eliminated, and an entry with $k,l\in\PP$ is owned by the root.
\end{enumerate}
\end{assumption}

Nested-dissection orderings satisfy \cref{asm:pivots}(i).
By \cref{lem:root}, \cref{asm:pivots}(ii) is equivalent to the invertibility of every local pivot block $D_v$ of \cref{sec:tree}; pivoting inside a local block is allowed, while \cref{asm:pivots}(iii) disallows delaying pivots to ancestors so that the tree structure stays fixed.
The tree, ports, local orderings, and owners do not change with $\theta$.

If $\Pi_{\PP}\in\{0,1\}^{m\times N}$ selects the ports, then \cref{asm:ports} gives $Q=\Pi_{\PP}^{T}\Qp$ and $R=\Rp\Pi_{\PP}$ with $\Qp\in\mathbb{C}^{m\times n_s}$, $\Rp\in\mathbb{C}^{n_r\times m}$, and $U=A^{-1}Q$ satisfies
\begin{equation}
\label{eq:blocks}
A_{\II\II}U_{\II}+A_{\II\PP}U_{\PP}=0,
\qquad
A_{\PP\II}U_{\II}+A_{\PP\PP}U_{\PP}=\Qp .
\end{equation}
Since $\II_{\mathrm{root}}=\II$, \cref{asm:pivots}(ii) makes $A_{\II\II}$ invertible, and eliminating $U_{\II}$ gives
\begin{equation}
\label{eq:measurement}
SU_{\PP}=\Qp,
\qquad
S=A_{\PP\PP}-A_{\PP\II}A_{\II\II}^{-1}A_{\II\PP},
\qquad
G=S^{-1},
\qquad
Z=\Rp G\Qp .
\end{equation}
Since $\det A=\det A_{\II\II}\det S$, the matrix $S\in\mathbb{C}^{m\times m}$ is invertible, and $Z=RA^{-1}Q$.

If $v$ owns $(k,l)$, both indices lie in $\EE_v\cup\CC_v$, because every unknown of $\II_v\setminus\EE_v$ is eliminated before $\EE_v$ and every unknown outside $\II_v$ coupled to $\EE_v$ belongs to $\CC_v$.
Let $\Pi_v\in\{0,1\}^{(e_v+c_v)\times N}$ select $\EE_v\cup\CC_v$, with $\EE_v$ first, and let $O_v\in\mathbb{C}^{(e_v+c_v)\times(e_v+c_v)}$ hold the entries owned by $v$ in these local coordinates, with zeros elsewhere (in particular, its trailing $\CC_v\times\CC_v$ block vanishes at every nonroot node).
Then
\begin{equation}
\label{eq:ownership}
A=\sum_{v\in\TT}\Pi_v^{T}O_v\Pi_v .
\end{equation}
Ownership is what lets the reverse sweep read every parameter derivative locally, at the front that owns it.

\subsection{Loss and full-domain adjoint gradient}
\label{sec:loss}
\label{sec:adjoint}

Each experiment $s$ has an observation $d_s\in\mathbb{C}^{n_r}$, a prediction $z_s(\theta)=Z_{:s}$, and a Hermitian positive semidefinite weight matrix $W_s$.
With $\|v\|_{W_s}^{2}=v^{*}W_sv$ and normalization $\Dobs=\sum_{s=1}^{n_s}\|d_s\|_{W_s}^{2}$, we minimize the normalized weighted least-squares misfit
\begin{equation}
\label{eq:vp-loss}
\Phi(\theta)=\frac{1}{2\Dobs}\sum_{s=1}^{n_s}\|\alpha_sz_s(\theta)-d_s\|_{W_s}^{2},
\qquad
r_s=\alpha_sz_s(\theta)-d_s .
\end{equation}
Known source amplitudes fix $\alpha_s=1$; when source amplitudes and phases are unknown, as in frequency-domain ultrasound tomography, variable projection \cite{GolubPereyra1973} eliminates each complex scalar $\alpha_s$ in closed form as $\alpha_s=(z_s^{*}W_sd_s)/(z_s^{*}W_sz_s)$.

\begin{assumption}[Parameterization and loss]
\label{asm:smooth}
\renewcommand{\theenumi}{(\roman{enumi})}%
\renewcommand{\labelenumi}{\theenumi}%
\expandafter\def\csname p@enumi\endcsname{\theassumption}%
\begin{enumerate}
\item\label[assumption]{asm:param} The sparsity pattern of $A(\theta)$ does not depend on $\theta$, and the map $\theta\mapsto A(\theta)$ is continuously differentiable.
\item\label[assumption]{asm:vp} Each $W_s$ is Hermitian positive semidefinite, $\Dobs>0$, and $z_s^{*}W_sz_s>0$ for every $s$ at the parameter values considered.
\end{enumerate}
\end{assumption}

Under \cref{asm:ownership} and \cref{asm:param}, each partial derivative splits by ownership,
\begin{equation}
\label{eq:dA-split}
\frac{\partial A}{\partial\theta_k}=\sum_{v\in\TT}\Pi_v^{T}\,\frac{\partial O_v}{\partial\theta_k}\,\Pi_v,
\qquad k=1,\dots,n_\theta ,
\end{equation}
and for a local parameterization, such as one coefficient block per grid cell, $\partial O_v/\partial\theta_k$ is nonzero only at the few owners of that block.

For complex matrices of equal size we use the real pairing $\ip{B}{M}=\Real\tr(B^{*}M)$.
The optimal scale gives $z_s^{*}W_sr_s=0$, so the variation of $\alpha_s$ drops out of the first variation of $\Phi$, and
\begin{equation}
\label{eq:data-seed}
d\Phi=\ip{E_\ell}{dZ},
\qquad
(E_\ell)_{:s}=\frac{\overline{\alpha_s}}{\Dobs}\,W_sr_s .
\end{equation}
This cancellation holds for the scalar loss only; the residual change used for a line-search step length, such as the Born step length of \cref{sec:usct}, must still differentiate $\alpha_sz_s$.
Since the constructions below use the loss only through $E_\ell$, they apply to any real loss $\Phi=\ell(Z)$ with $d\Phi=\ip{E_\ell}{dZ}$.

Differentiating $Z=RA^{-1}Q$ gives $dZ=-RA^{-1}(dA)A^{-1}Q$.
With the forward fields $U=A^{-1}Q$ and the adjoint fields $\Lambda=A^{-*}R^{*}E_\ell$, \cref{eq:data-seed} becomes the adjoint-state formula \cite{Plessix2006}
\begin{equation}
\label{eq:adjoint}
\frac{\partial\Phi}{\partial\theta_k}=-\ip{\Lambda U^{*}}{\frac{\partial A}{\partial\theta_k}},
\qquad k=1,\dots,n_\theta .
\end{equation}
Both $U$ and $\Lambda$ have $n_s$ columns of length $N$, so the volume data read and written grow in proportion to $n_sN$.
For the complex non-Hermitian matrices of \cref{sec:models}, the Direct-Adjoint baseline of \cref{sec:setup} obtains them from one sparse LU factorization of $A$, with solves by its conjugate transpose for $\Lambda$, and evaluates \cref{eq:adjoint} in batches of columns.
The Response-Block baseline forms $U$ and $\Psi=A^{-*}R^{*}$ once and sets $\Lambda=\Psi E_\ell$.
Same-tree expansion, \STExp, shares the elimination tree and local elimination factors of \cref{sec:tree} with \PORTER, lifting and contracting the $n_s$-column forward and adjoint fields directly on the tree instead of summing them at the root; it thus serves as a same-tree volume-field adjoint control.

\subsection{Two model problems}
\label{sec:models}

\paragraph{Ultrasound computed tomography}
In two-dimensional ring-array ultrasound tomography \cite{Ali2024}, the time-harmonic acoustic pressure $u_s$ for excitation $q_s$ at angular frequency $\omega$ satisfies the Helmholtz equation on a square domain $\Omega\subset\mathbb{R}^{2}$ surrounded by a perfectly matched layer (PML) approximating an unbounded medium,
\begin{equation}
\label{eq:usct-pde}
\Delta u_s+\omega^{2}\chi^{2}u_s=-q_s \quad \text{in }\Omega,
\qquad
\chi=c^{-1}-\iu\frac{a}{2\pi},
\end{equation}
where $c$ is the sound speed and $a$, in $\mathrm{Np}/(\mathrm{m}\cdot\mathrm{Hz})$, is the slope of an attenuation growing linearly with frequency.
Discretizing \cref{eq:usct-pde} on a uniform grid via a PML-stretched nine-point finite-difference scheme with mass averaging \cite{Ali2024} produces a sparse complex matrix $A(c,a)$ whose derivatives $\partial A/\partial c_j$ and $\partial A/\partial a_j$ are supported on the nine-point stencil of grid point $j$ (explicit matrix assembly in the supplementary materials).
Because spatially varying medium and PML weights multiply the mass-averaging operator on the right alongside nonsymmetric nine-point PML cross-terms, $A^{T}\neq A$ and $A^{*}\neq A$, so discrete reciprocity cannot eliminate the adjoint solves.
The ring-array transducers define the port set $\PP$ inside the grid away from the PML, with co-located channels kept as separate rows of $\Rp$.

\paragraph{Electrical impedance tomography}
In electrical impedance tomography on a disk $\Omega\subset\mathbb{R}^{2}$ with conductivity $\sigma>0$ and $L$ boundary electrodes $\Gamma_1,\dots,\Gamma_L\subset\partial\Omega$, the complete electrode model \cite{Somersalo1992} couples the interior electric potential $u$ and electrode potentials $U_\ell$ through
\begin{equation}
\label{eq:cem-pde}
\begin{aligned}
-\nabla\cdot(\sigma\nabla u)&=0 \;\;\text{in }\Omega,
&
\sigma\frac{\partial u}{\partial n}&=0 \;\;\text{on }\partial\Omega\setminus\bigcup_{\ell=1}^{L}\Gamma_\ell,\\
u+z_\ell\sigma\frac{\partial u}{\partial n}&=U_\ell \;\;\text{on }\Gamma_\ell,
&
\int_{\Gamma_\ell}\sigma\frac{\partial u}{\partial n}\,\mathrm{d}\Gamma&=I_\ell\quad(\ell=1,\dots,L),
\end{aligned}
\end{equation}
with contact impedances $z_\ell>0$, outward normal $n$, boundary measure $\mathrm{d}\Gamma$, balanced currents $\sum_{\ell=1}^{L}I_\ell=0$, and zero-mean gauge $\sum_{\ell=1}^{L}U_\ell=0$.
A piecewise-linear (P1) finite-element discretization with one log-conductivity parameter $x_t$ per mesh cell ($\sigma_t=e^{x_t}$) and one grounded reference electrode yields the real symmetric positive definite matrix $A(x)=A_z+\sum_t e^{x_t}K_t$, where $A_z\succeq0$ collects the contact terms and $K_t\succeq0$ is the element stiffness matrix of cell $t$ (mesh and grounding details in the supplementary materials).
The $m=L-1$ remaining electrode potentials form the ports $\PP$, the zero-mean gauge is restored by a linear projection absorbed into $\Rp\in\mathbb{R}^{L\times(L-1)}$, and $L-1$ balanced unit-current patterns form the experiments ($L\in\{16,32,64\}$ in \cref{sec:eit}).
Because $A$ is real symmetric, one set of electrode fields serves both the forward and adjoint problems.

\section{Differentiating through a port-preserving elimination tree}
\label{sec:tree}

We organize all three passes of an inverse query---forward elimination, reverse differentiation, and the linearized Born pass---on one port-preserving tree $\TT$, reusing the local transfers across passes so that contracting over experiments at the root removes $n_s$ from every interior front; an inverse of a local block denotes a solve with its factorization.

\subsection{Elimination to the ports}
\label{sec:fronts}

Node $v$ assembles its front from its owned entries and the contributions of its children,
\begin{equation}
\label{eq:front}
F_v=O_v+\sum_{j\in\ch(v)}J_{vj}S_jJ_{vj}^{T}
=\begin{bmatrix}D_v & E_v\\ C_v & H_v\end{bmatrix},
\end{equation}
where $J_{vj}\in\{0,1\}^{(e_v+c_v)\times c_j}$ places the retained unknowns $\CC_j$ of child $j$ into $\EE_v\cup\CC_v$ (well defined because $\CC_j\subseteq\EE_v\cup\CC_v$ by \cref{asm:pivots}(i)).
The leading block $D_v\in\mathbb{C}^{e_v\times e_v}$ belongs to $\EE_v$ and the trailing block $H_v$ to $\CC_v$, contributions of two children to the same unknown add, and $v$ passes the Schur complement
\begin{equation}
\label{eq:schur}
S_v=H_v-C_vD_v^{-1}E_v\in\mathbb{C}^{c_v\times c_v}.
\end{equation}
We call
\begin{equation}
\label{eq:lifts}
X_v=D_v^{-1}E_v,
\qquad
Y_v=C_vD_v^{-1},
\qquad
L_v=\begin{bmatrix}-Y_v & I\end{bmatrix},
\qquad
V_v=\begin{bmatrix}-X_v\\ I\end{bmatrix}
\end{equation}
the transfers and the left and right lifts of $v$.
Because $\EE_v$ holds no sources or receivers, the eliminated equations give $u_{\EE_v}=-X_vu_{\CC_v}$ and $\lambda_{\EE_v}=-Y_v^{*}\lambda_{\CC_v}$, so $V_v$ lifts a forward field on $\CC_v$ to $\EE_v\cup\CC_v$ and $L_v^{*}$ lifts an adjoint field.

\begin{lemma}[Elimination to the ports]
\label{lem:root}
Let \cref{asm:pivots}(i), (iii), and (v) hold.
\begin{itemize}
\item[(a)] For every $v\in\TT$, $\det A_{\II_v\II_v}=\det D_v\prod_{j\in\ch(v)}\det A_{\II_j\II_j}$; in particular, \cref{asm:pivots}(ii) holds if and only if every $D_v$ is invertible.
\item[(b)] If $D_v$ is invertible, then $L_vF_v=\begin{bmatrix}0 & S_v\end{bmatrix}$ and $F_vV_v=\begin{bmatrix}0\\ S_v\end{bmatrix}$.
\item[(c)] Let $A^{(v)}$ be the matrix on $\II_v\cup\CC_v$ assembled from the entries owned by the nodes of the subtree rooted at $v$.
If every $D_w$ in that subtree is invertible, then $S_v$ is the Schur complement of the block $A_{\II_v\II_v}$ in $A^{(v)}$.
\item[(d)] Under \cref{asm:pivots}, $S_{\mathrm{root}}=S$.
\end{itemize}
\end{lemma}

\begin{proof}
Part (b) follows by multiplying out the blocks, and (a) and (c) follow by induction from the leaves.
Every entry with both indices in $\II_v$ is owned inside the subtree, so $A^{(v)}$ coincides with $A$ on $\II_v\times\II_v$.
By \cref{asm:pivots}(i), the blocks of $A^{(v)}$ on the sets $\II_j$, $j\in\ch(v)$, are uncoupled and contain no entry owned by $v$, so eliminating them yields the contributions $S_j$, which form $F_v$ together with $O_v$.
The Schur determinant formula and the quotient property of Schur complements give (a) and (c), and (c) at the root, where $A^{(\mathrm{root})}=A$ and $\CC_{\mathrm{root}}=\PP$, is (d).
\end{proof}

In the computation, the dense root matrix is inverted explicitly, $G=S_{\mathrm{root}}^{-1}$; because $m\le1024$ in our experiments, this single inversion has negligible cost and $G$ is reused across port predictions, root seeds, and Born passes.

\subsection{Root seed, reverse sweep, and Born pass}
\label{sec:root-seed}
\label{sec:reverse}
\label{sec:born}
\label{sec:algorithm}

Substituting the derivative $dZ=-\Rp G(dS)G\Qp$ of \cref{eq:measurement} into \cref{eq:data-seed} gives the root seed,
\begin{equation}
\label{eq:root-seed}
\begin{aligned}
d\Phi&=\ip{\Broot}{dS}, & \Broot&=P_{\mathrm{root}}Q_{\mathrm{root}}^{*},\\
P_{\mathrm{root}}&=-G^{*}\Rp^{*}E_\ell, & Q_{\mathrm{root}}&=G\Qp .
\end{aligned}
\end{equation}
The product of the two $n_s$-column factors sums one outer product per experiment into a single $m\times m$ matrix; this is the contraction over experiments.
Since $G$ is invertible, $\rank\Broot=\rank(\Rp^{*}E_\ell\Qp^{*})\le\min(m,n_r,n_s)$.
The contraction truncates no rank and preserves the gradient of $\Phi$, although the contribution of an individual experiment cannot in general be recovered from the sum.
In terms of the fields of \cref{sec:adjoint}, $Q_{\mathrm{root}}=U_{\PP}$ and $P_{\mathrm{root}}=-\Lambda_{\PP}$.

\begin{figure}[tbhp]
\centering
\input{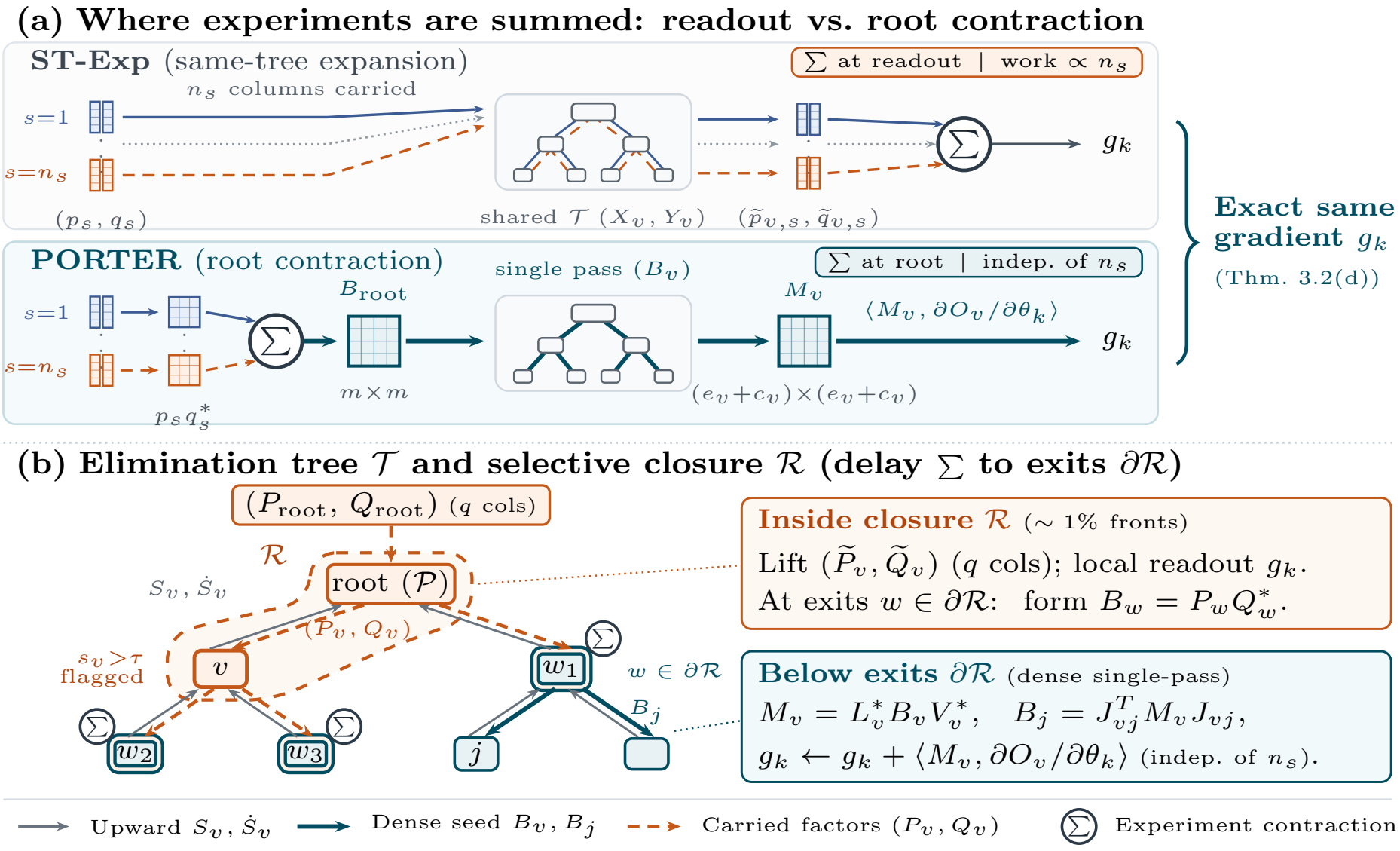}
\caption{Data flow on a port-preserving elimination tree.
(a)~Comparison of where the experiment sum is taken: \STExp carries all $n_s$ factor columns $(p_s,q_s)$ down the shared tree $\TT$ and sums at readout (work $\propto n_s$), whereas \PORTER contracts the outer products $p_sq_s^{*}$ once into the $m\times m$ root seed $\Broot$ and propagates dense seeds $B_v$ and local cotangents $M_v$ independently of $n_s$; both yield the exact same gradient $g_k$ (\cref{thm:exact}(d)).
(b)~Three-level elimination tree showing upward Schur and Born messages $(S_v,\dot S_v)$ alongside selective factor routing (\cref{sec:closure}): factors $(P_v,Q_v)$ remain uncontracted across the ancestor closure $\RR$ of flagged high-amplification fronts ($s_v>\tau$) and contract into dense seeds $B_w=P_wQ_w^{*}$ at its exits $w\in\partial\RR$, below which single-pass dense propagation resumes.}
\label{fig:schematic}
\end{figure}

Differentiating \cref{eq:schur} yields $dS_v=dH_v-dC_vX_v-Y_v\,dE_v+Y_v\,dD_vX_v=L_v\,dF_v\,V_v$, so \cref{eq:front} gives $\ip{B_v}{dS_v}=\ip{L_v^{*}B_vV_v^{*}}{dO_v}+\sum_{j\in\ch(v)}\ip{J_{vj}^{T}(L_v^{*}B_vV_v^{*})J_{vj}}{dS_j}$.
Starting from $\Broot$, each node $v$ therefore receives a seed $B_v\in\mathbb{C}^{c_v\times c_v}$ from its parent, forms
\begin{equation}
\label{eq:reverse}
M_v=L_v^{*}B_vV_v^{*}
=\begin{bmatrix}Y_v^{*}B_vX_v^{*} & -Y_v^{*}B_v\\ -B_vX_v^{*} & B_v\end{bmatrix},
\end{equation}
and sends $B_j=J_{vj}^{T}M_vJ_{vj}$ to each child $j\in\ch(v)$.
The gradient is read from the owned coefficients,
\begin{equation}
\label{eq:gradient}
g_k=\sum_{v\in\TT}\ip{M_v}{\frac{\partial O_v}{\partial\theta_k}},
\qquad k=1,\dots,n_\theta .
\end{equation}
Only the entries of $M_v$ owned by $v$ and touched by an active parameter $k\in\mathcal{K}_v=\{k:\partial O_v/\partial\theta_k\neq0\}$ enter \cref{eq:gradient}, a few per parameter for the models of \cref{sec:models}.
Off-diagonal coefficients, such as mass-averaged stencil entries or element-stiffness entries, are paired in the same way as diagonal ones.
Like selected inversion \cite{Takahashi1973,LinSelInv2011,Amestoy2015,JacquelinLinYang2018}, the downward recursion \cref{eq:reverse} recovers only the needed local entries of an inverse expression, here the port-seeded outer product $-\Lambda U^{*}$ rather than $A^{-1}$ itself, without forming $U$ or $\Lambda$; \cref{fig:schematic} shows the data flow.

For a real direction $\delta\theta\in\mathbb{R}^{n_\theta}$, let $\dot O_v=\sum_k\delta\theta_k\,\partial O_v/\partial\theta_k$.
From the leaves to the root, set
\begin{equation}
\label{eq:born}
\dot F_v=\dot O_v+\sum_{j\in\ch(v)}J_{vj}\dot S_jJ_{vj}^{T},
\qquad
\dot S_v=L_v\dot F_vV_v,
\end{equation}
and finally
\begin{equation}
\label{eq:born-Z}
\dot Z=-\Rp G\dot S_{\mathrm{root}}G\Qp .
\end{equation}
By the Schur differential identity $dS_v=L_v\,dF_v\,V_v$ above, linearizing \cref{eq:front,eq:schur} gives \cref{eq:born}.
The Born response $\dot Z$ gives the step lengths of the inversions in \cref{sec:usct}.
Across an edge of $\TT$, elimination passes $S_j$ upward, the Born pass passes $\dot S_j$ upward, and the reverse sweep passes $B_j$ downward.
\Cref{alg:porter} collects the three passes for one parameter value, and with $\tau=\infty$ it performs root contraction at every node.
Its score $s_v$, threshold $\tau$, and closure branch are explained in \cref{sec:closure}.

\begin{algorithm}[t]
\caption{One evaluation of $\Phi$, $\nabla_\theta\Phi$, and the Born response $\dot Z$}
\label{alg:porter}
\begin{algorithmic}[1]
\REQUIRE tree $\TT$, $O_v(\theta)$ and $\partial O_v/\partial\theta_k$, $\Qp$, $\Rp$, $d_s$, $W_s$, $\tau$, optional $\delta\theta$
\ENSURE loss $\Phi$, gradient $g=\nabla_\theta\Phi$, and (if $\delta\theta$ given) Born response $\dot Z$
\STATE $g\leftarrow 0$, $\mathcal{F}_\tau\leftarrow\emptyset$.
\FORALL{$v\in\TT$ in leaf-to-root order}
\STATE Assemble $F_v$; factor $D_v$; form $X_v,Y_v,S_v$. \COMMENT{\cref{eq:front,eq:schur,eq:lifts}}
\STATE If $s_v=\max(\|X_v\|_{\max},\|Y_v\|_{\max})>\tau$, add $v$ to $\mathcal{F}_\tau$. \COMMENT{\cref{sec:closure}}
\ENDFOR
\STATE Form closure $\RR$ of $\mathcal{F}_\tau$ ($\mathrm{root}\in\RR$ if $\mathcal{F}_\tau\neq\emptyset$); $G\leftarrow S_{\mathrm{root}}^{-1}$, $Z\leftarrow\Rp G\Qp$. \COMMENT{\cref{eq:measurement}}
\STATE Compute $\Phi,E_\ell$; set $P_{\mathrm{root}}\leftarrow -G^{*}\Rp^{*}E_\ell$, $Q_{\mathrm{root}}\leftarrow G\Qp$. \COMMENT{\cref{eq:vp-loss,eq:data-seed,eq:root-seed}}
\STATE If $\RR=\emptyset$, form $\Broot\leftarrow P_{\mathrm{root}}Q_{\mathrm{root}}^{*}$.
\FORALL{$v\in\TT$ in root-to-leaf order}
\IF{$v\in\RR$}
\STATE $\widetilde P_v\leftarrow L_v^{*}P_v$, $\widetilde Q_v\leftarrow V_vQ_v$; $g_k\leftarrow g_k+\Real\tr\bigl(\widetilde P_v^{*}(\partial O_v/\partial\theta_k)\widetilde Q_v\bigr)$ ($k\in\mathcal{K}_v$).
\STATE For each $j\in\ch(v)$: $P_j\leftarrow J_{vj}^{T}\widetilde P_v$, $Q_j\leftarrow J_{vj}^{T}\widetilde Q_v$; if $j\notin\RR$, set $B_j\leftarrow P_jQ_j^{*}$.
\ELSE
\STATE Form $M_v$; update $g_k$ ($k\in\mathcal{K}_v$); $B_j\leftarrow J_{vj}^{T}M_vJ_{vj}$ ($j\in\ch(v)$). \COMMENT{\cref{eq:reverse}, \cref{eq:gradient}}
\ENDIF
\ENDFOR
\IF{$\delta\theta$ is given}
\FORALL{$v\in\TT$ in leaf-to-root order}
\STATE Assemble $\dot F_v$; compute $\dot S_v\leftarrow L_v\dot F_vV_v$. \COMMENT{\cref{eq:born}}
\ENDFOR
\STATE $\dot Z\leftarrow -\Rp G\dot S_{\mathrm{root}}G\Qp$. \COMMENT{\cref{eq:born-Z}}
\ENDIF
\RETURN $\Phi$, $g$, and (if $\delta\theta$ given) $\dot Z$
\end{algorithmic}
\end{algorithm}

\subsection{Exactness}
\label{sec:exactness}
\label{sec:finite}

\begin{theorem}[Exactness of the reverse sweep]
\label{thm:exact}
Let \cref{asm:structure,asm:smooth} hold, let $\Broot$ be given by \cref{eq:root-seed}, and let $M_v$, $B_j$, and $g$ be defined by \cref{eq:reverse,eq:gradient}.
\begin{itemize}
\item[(a)] For every $v\in\TT$, $M_v=-(\Pi_v\Lambda)(\Pi_vU)^{*}$; that is, $M_v$ is the restriction of $-\Lambda U^{*}$ to the local coordinates $\EE_v\cup\CC_v$.
\item[(b)] The vector $g$ equals $\nabla_\theta\Phi$ as given by the adjoint formula \cref{eq:adjoint}.
\item[(c)] For every $\delta\theta\in\mathbb{R}^{n_\theta}$, the matrix $\dot Z$ in \cref{eq:born-Z} is the directional derivative of $Z$ in direction $\delta\theta$, and $\ip{g}{\delta\theta}=\ip{E_\ell}{\dot Z}$.
\item[(d)] Let $\Broot=P_0Q_0^{*}$ be any factorization with $q$ columns, set $(P_{\mathrm{root}},Q_{\mathrm{root}})=(P_0,Q_0)$, and propagate $P_j=J_{vj}^{T}L_v^{*}P_v$ and $Q_j=J_{vj}^{T}V_vQ_v$.
Then $B_v=P_vQ_v^{*}$ and $M_v=(L_v^{*}P_v)(V_vQ_v)^{*}$ for every $v\in\TT$.
This statement holds for arbitrary transfers $X_v$ and $Y_v$.
\end{itemize}
\end{theorem}

\begin{proof}
By \cref{asm:ports,asm:ownership}, no unknown of $\II_v$ carries a source or receiver, and every entry of $A$ touching $\II_v$ is owned inside the subtree of $v$; hence the $\II_v$-rows of $A^{(v)}$ in \cref{lem:root}(c) coincide with those of $A$ on $\II_v\cup\CC_v$, and eliminating $\II_v\setminus\EE_v$ yields $D_vU_{\EE_v}+E_vU_{\CC_v}=0$ and, for $A^{*}$ (whose front at $v$ is $F_v^{*}$), $D_v^{*}\Lambda_{\EE_v}+C_v^{*}\Lambda_{\CC_v}=0$.
Thus $\Pi_vU=V_vU_{\CC_v}$ and $\Pi_v\Lambda=L_v^{*}\Lambda_{\CC_v}$.
We show by induction from the root that $B_v=-\Lambda_{\CC_v}U_{\CC_v}^{*}$.
At the root, eliminating $U_{\II}$ in \cref{eq:blocks} gives $U_{\PP}=G\Qp=Q_{\mathrm{root}}$, and the same elimination on $A^{*}\Lambda=\Pi_{\PP}^{T}\Rp^{*}E_\ell$ (with root Schur complement $S^{*}$) gives $\Lambda_{\PP}=G^{*}\Rp^{*}E_\ell=-P_{\mathrm{root}}$, so $\Broot=-\Lambda_{\PP}U_{\PP}^{*}$ by \cref{eq:root-seed}.
If $B_v=-\Lambda_{\CC_v}U_{\CC_v}^{*}$, then \cref{eq:reverse} gives $M_v=L_v^{*}B_vV_v^{*}=-(\Pi_v\Lambda)(\Pi_vU)^{*}$, which is (a) at $v$, and since $J_{vj}^{T}\Pi_v$ selects $\CC_j$ for each child $j$, $B_j=J_{vj}^{T}M_vJ_{vj}=-\Lambda_{\CC_j}U_{\CC_j}^{*}$, completing the induction.
For (b), substituting (a) into \cref{eq:gradient} and using $\ip{\Pi_vX\Pi_v^{T}}{Y}=\ip{X}{\Pi_v^{T}Y\Pi_v}$ with \cref{eq:dA-split} gives $g_k=-\ip{\Lambda U^{*}}{\partial A/\partial\theta_k}$, which is \cref{eq:adjoint}.
For (c), linearizing \cref{eq:front,eq:schur} in direction $\delta\theta$ shows by leaf-to-root induction that $\dot F_v=dF_v[\delta\theta]$ and $\dot S_v=dS_v[\delta\theta]$; by \cref{lem:root}(d) and \cref{eq:measurement}, $\dot Z=dZ[\delta\theta]$, and part (b) with \cref{eq:data-seed} yields $\ip{g}{\delta\theta}=\ip{E_\ell}{\dot Z}$.
For (d), if $B_v=P_vQ_v^{*}$, then associativity alone gives $M_v=(L_v^{*}P_v)(V_vQ_v)^{*}$ and $B_j=J_{vj}^{T}M_vJ_{vj}=P_jQ_j^{*}$, using no property of $X_v$ and $Y_v$.
\end{proof}

In particular, the Born response and the gradient evaluate the same identity on the same transfers, upward and downward, respectively.
By \cref{thm:exact}(d), the source columns may be summed at the root or carried down the tree as a factor pair, possibly with fewer than $n_s$ columns: if $\Qp=B_QC_Q$ exactly with $q$ columns in $B_Q$, then $\Broot=-[G^{*}\Rp^{*}E_\ell C_Q^{*}][GB_Q]^{*}$ and no mode is truncated.
This choice leaves exact results unchanged, and \cref{sec:cost,sec:risk} show how it affects cost and rounding.
A discrete mean-value counterpart of \cref{thm:exact} also decomposes exact finite loss differences $\Phi^{(1)}-\Phi^{(0)}$ across fronts for two states sharing the tree and ports; its derivation appears in the supplementary materials, and \cref{sec:agreement} checks it directly against independently solved loss differences.

\section{Where to contract the experiment dimension}
\label{sec:cost}

By \cref{thm:exact}(d), summing the experiment columns at the root or carrying them down the tree yields the same exact gradient, so the choice is governed by computational cost.
This section establishes how root contraction removes $n_s$ from dense front work under two-dimensional dissection, derives the arithmetic crossover with same-tree expansion, and frames the three-level crossover decomposition from logical operations to kernel tiling and GPU throughput; all counts are in complex multiply--accumulate terms with the transfers $X_v$ and $Y_v$ available from elimination.

\subsection{Two orders and their cost under nested dissection}
\label{sec:two-orders}
\label{sec:work}

Root contraction forms $\Broot$ once and propagates dense $c_v\times c_v$ seeds, so that forming the blocks of $M_v$ in \cref{eq:reverse} and the child seeds costs $d_v$ terms at node $v$, independently of the number of experiments.
Same-tree expansion instead carries the factor pair of \cref{thm:exact}(d) with $q$ columns, and lifting both factors and reading the $\nu_v$ owned parameter entries of $v$ cost $b_v$ terms per column, where evaluating $Y_v^{*}B_v$, $B_vX_v^{*}$, and $(Y_v^{*}B_v)X_v^{*}$ in \cref{eq:reverse} gives
\begin{equation}
\label{eq:dense-work}
d_v=2e_vc_v^{2}+e_v^{2}c_v,
\qquad
b_v=2e_vc_v+\nu_v .
\end{equation}
For the factor pair \cref{eq:root-seed}, $q=n_s$, and $q$ is smaller if $\Qp$ has an exact factorization with fewer columns; for one diagonal readout per eliminated unknown, $\nu_v=e_v$.

\begin{assumption}[Geometry]
\label{asm:geometry}
The tree $\TT$ comes from a balanced geometric bisection of $N$ unknowns on a square grid with bounded aspect ratio, fixed stencil radius, and bounded leaf size, and it is port-protected: as in \cref{sec:ports}, no port is eliminated before the root.
Fronts have their actual sizes or a bounded padding, dense operations use classical arithmetic, and \cref{asm:pivots}(iii) holds.
\end{assumption}

\begin{theorem}[Port-protected dissection]
\label{thm:work}
Let \cref{asm:ports,asm:geometry} hold, with $m$ ports at arbitrary grid locations.
\begin{itemize}
\item[(a)] Fresh elimination costs $\Theta(N^{3/2}+m^{3})$ when the dense root inverse is computed explicitly.
\item[(b)] The dense reverse sweep of root contraction costs $\sum_vd_v=O(N^{3/2}+m^{3})$, independently of $n_s$.
With diagonal weights $W_s$ and bounded-support sampling, the port predictions, the loss, and $\Broot$ cost $O(m^{2}n_s+n_rn_s)$.
\item[(c)] Let $n_{\mathrm{flag}}\ge1$ fronts be flagged, with ancestor closure $\RR$ and exits $\partial\RR$, the children outside $\RR$ of nodes in $\RR$.
The work that depends on the $q$ carried columns inside the closure and at its exits is
\begin{equation}
\label{eq:closure-work}
q\Bigl(\sum_{v\in\RR}(2e_vc_v+\nu_v)+\sum_{w\in\partial\RR}c_w^{2}\Bigr)
=O\bigl(q\{N(1+\log n_{\mathrm{flag}})+\sqrt N\,m+m^{2}\}\bigr),
\end{equation}
where $\sum_v\nu_v=O(N)$.
\end{itemize}
\end{theorem}

\begin{proof}
Let $\TT_d$ be the nodes at depth $d\ge0$.
Under \cref{asm:geometry}, $|\TT_d|\le2^{d}$, and each $v\in\TT_d$ governs a subdomain $\Omega_v$ of side $\ell_d=\Theta(\sqrt N\,2^{-d/2})$ and area $|\Omega_v|=\Theta(\ell_d^{2})$, the subdomains of one level being pairwise disjoint.
Since no port is eliminated before the root, $e_v=O(\ell_d)$ and $c_v=O(\ell_d+p_v)$, where $p_v$ counts the protected ports inside $\Omega_v$, so that $\sum_{v\in\TT_d}p_v\le m$ and $\sum_{v\in\TT_d}p_v^{2}\le m^{2}$.
The elimination work and $d_v$ at $v$ are therefore $O(\ell_d^{3}+\ell_d^{2}p_v+\ell_dp_v^{2})$; summing over $v\in\TT_d$ and then over $d\ge0$ gives $O(N^{3/2}+Nm+\sqrt N\,m^{2})=O(N^{3/2}+m^{3})$ by Young's inequality.
Explicit root inversion adds $\Theta(m^{3})$, establishing the upper bounds in (a) and (b), while forming $Q_{\mathrm{root}}$, $P_{\mathrm{root}}$, $\Broot$, $Z$, $\Phi$, and $E_\ell$ under bounded-support sampling and diagonal $W_s$ costs $O(m^{2}n_s+n_rn_s)$.
The lower bound in (a) holds because either $m^{3}=\Omega(N^{3/2})$ or at least half of the $\Theta(\sqrt N)$ top-separator unknowns are eliminated densely at the root.
For (c), $\RR$ is a union of $n_{\mathrm{flag}}$ root-to-node paths, so $|\RR\cap\TT_d|\le\min(2^{d},n_{\mathrm{flag}})$, and splitting the sum of $\ell_d^{2}$ at $d_0=\lceil\log_2n_{\mathrm{flag}}\rceil$ gives $\sum_{v\in\RR}e_vc_v=O(N(1+\log n_{\mathrm{flag}})+\sqrt N\,m)$.
The exits $\partial\RR$ form an antichain, so their subdomains are pairwise disjoint with $\ell_{d(w)}^{2}=\Theta(|\Omega_w|)$, giving $\sum_{w\in\partial\RR}c_w^{2}=O(N+m^{2})$, which together with $\sum_v\nu_v=O(N)$ yields \cref{eq:closure-work}.
\end{proof}

A ring-port example in the supplementary materials shows that even a single flagged leaf can incur $\Omega(qN)$ closure work.
For $m=O(\sqrt N)$ the closure bound is $O(qN(1+\log n_{\mathrm{flag}}))$, of lower order than fresh elimination when $q(1+\log n_{\mathrm{flag}})=o(\sqrt N)$, and it reaches the $O(qN\log N)$ order of same-tree expansion when every front is flagged.
\Cref{tab:cost} adds the volume-field strategies of \cref{sec:adjoint}, with $n_b$ columns per batch and sparse triangular solves of cost $O(N\log N)$ under \cref{asm:geometry}; at $n_s=16$ the expanded reference work is the smaller one.

\begin{table}[tbhp]
\centering
\caption{Reverse work and experiment-dependent storage per gradient (\cref{asm:geometry}, $m=O(\sqrt N)$; \PORTER and \STExp share forward elimination).
Reference counts use the $N=799^2$ interior unknowns of an $801^2$ grid with $m=n_r=512$ (8 real ops/MAC; GF is GFLOP).
\PORTER lists $\sum_vd_v$ (root products add $\le3.22$~GF) and root factors (excluding $n_s$-independent 3.07~GiB buffers); Response-Block omits its $n_s+n_r$ sparse solves; Direct-Adjoint uses $2n_s$ solves per gradient ($3n_s$ with Born in \cref{sec:usct}), with dashes marking solver-dependent fill-in.}
\label{tab:cost}
\footnotesize
\setlength{\tabcolsep}{3pt}
\begin{tabular}{@{}lllll@{}}
\toprule
 & & & \multicolumn{2}{c}{Reference count, $n_s=16$ / $512$}\\
\cmidrule(l){4-5}
Strategy & Reverse work & Per-exp.\ mem. & Work (GF) & Storage\\
\midrule
\PORTER & $\sum_vd_v+O(m^{2}n_s+n_rn_s)$ & $O(mn_s)$ & 219.63 / 219.63 & 0.25 / 8.00 MiB\\
\STExp & $n_s\sum_vb_v=O(n_sN\log N)$ & $O(n_sN)$ & 13.27 / 424.70 & 0.30 / 9.74 GiB\\
Direct-Adjoint & $2n_s$ solves $+\,O(n_s\,\mathrm{nnz}(A))$ & $O(n_bN)$ & --- & ---\\
Response-Block & $n_s+n_r$ solves $+\,O(n_rn_sN)$ & $O((n_s+n_r)N)$ & 41.84 / 1338.82 & 5.02 / 9.74 GiB\\
\bottomrule
\end{tabular}
\end{table}

\subsection{Crossover and GPU throughput}
\label{sec:switch}
\label{sec:traffic}

For a fixed ancestor closure $\RR$, comparing the hybrid work of carrying $q$ columns through $\RR$ and switching to dense seeds at its exits $\partial\RR$ against full expansion yields the exact arithmetic crossover.

\begin{proposition}[Fixed-closure crossover]
\label{prop:switch}
Fix the transfers and an ancestor closure $\RR$ (with $\partial\RR=\{\mathrm{root}\}$ when $\RR=\emptyset$), and count work by \cref{eq:dense-work}.
Then the saving of the fixed-closure policy over full same-tree expansion is
\begin{equation}
\label{eq:saving}
W_{\mathrm{exp}}-W_{\mathrm{hyb}}=q\beta-\mathcal{D},
\qquad
\beta=\sum_{v\notin\RR}b_v-\sum_{w\in\partial\RR}c_w^{2},
\qquad
\mathcal{D}=\sum_{v\notin\RR}d_v .
\end{equation}
If $\beta>0$, the smallest number of columns for which the fixed-closure policy is strictly cheaper is $\qcrit=\lfloor\mathcal{D}/\beta\rfloor+1$; if $\beta\le0$, there is no strict crossover.
\end{proposition}

\begin{proof}
The fixed-closure and expanded works are $q\sum_{v\in\RR}b_v+q\sum_{w\in\partial\RR}c_w^{2}+\mathcal{D}$ and $q\sum_{v\in\TT}b_v$, whose difference is \cref{eq:saving}.
\end{proof}

In \cref{sec:experiments} we use \cref{eq:saving} with $\RR=\emptyset$ to compute $\qcrit$ and choose $\RR$ solely for rounding protection (\cref{sec:closure}).
Extensions to a general single-switch dynamic program over arbitrary closures and to a two-level memory communication model \cite{HongKung1981,Ballard2011} (showing that data movement can cross asymptotically earlier than operation counts) appear in the supplementary materials; on the tested GPU grids, the earlier elapsed-time crossover is instead governed by kernel tiling and matrix-product throughput.

\begin{remark}[Three-level crossover decomposition and GPU throughput]
\label{rem:gemm}
On a GPU, elapsed time decomposes into padded hardware operations $\mathsf{F}$ and measured effective throughput $\mathsf{R}$, so the time ratio between expansion and root contraction satisfies the identity
\begin{equation}
\label{eq:throughput-ratio}
\frac{t_{\mathrm{exp}}(q)}{t_{\mathrm{dense}}}
=\frac{\mathsf{F}_{\mathrm{exp}}(q)/\mathsf{F}_{\mathrm{dense}}}{\mathsf{R}_{\mathrm{exp}}(q)/\mathsf{R}_{\mathrm{dense}}}.
\end{equation}
The crossover therefore separates into three measurable levels examined in \cref{sec:crossover}: the logical arithmetic threshold $\qcrit$ of \cref{prop:switch}, a lower hardware operation-count crossover induced by kernel tile padding, and an even earlier elapsed-time crossover because depth-grouped dense front products feed large batched matrices to GPU Tensor cores ($\mathsf{R}_{\mathrm{dense}}>\mathsf{R}_{\mathrm{exp}}(q)$) and sustain higher arithmetic intensity (\AI) \cite{Williams2009}.
\end{remark}

\section{Protecting the reverse sweep at high-amplification fronts}
\label{sec:risk}

Root contraction forms the dense seed $P_{\mathrm{root}}Q_{\mathrm{root}}^{*}$ in working precision, whereas carrying the factors gives the same result in exact arithmetic by \cref{thm:exact}(d).
This section answers three practical questions: when early summation loses floating-point accuracy, how to protect only the small subset of high-amplification fronts, and which part of the total gradient error lies in forward elimination and cannot be fixed by the reverse sweep.

\subsection{Rounding before or after lifting}
\label{sec:rounding}

Let $\zeta=w_L^{*}Bw_R$ be a readout of a seed $B=PQ^{*}$ with $q$ columns (dropping the node subscript $v$), where $w_L,w_R$ represent the lift vectors to the owned entry, so $\zeta=xy^{*}$ with $x=w_L^{*}P$ and $y=w_R^{*}Q$.
Large lifts can still yield small lifted vectors $x$ and $y$, so that $|\zeta|\ll|w_L|^{T}|P|\,|Q|^{T}|w_R|$ and rounding a dense intermediate seed can destroy this cancellation.
For given $(w_L,w_R)$, the next theorem compares single-step lifting before versus after dense formation; across multiple levels, intermediate lift rounding accumulates by products of transfer moduli.

\begin{theorem}[Rounding before or after lifting]
\label{thm:round}
Fix the lift vectors $(w_L,w_R)$ and the factors $P$ and $Q$, and suppose that $x$, $y$, and $\zeta$ are nonzero.
Let the lifts have amplification factors $\mu_L=\bigl\||w_L|^{T}|P|\bigr\|_2/\|x\|_2$ and $\mu_R=\bigl\||w_R|^{T}|Q|\bigr\|_2/\|y\|_2$, and let the readout have the cancellation ratio $\rho=|\zeta|/(\|x\|_2\|y\|_2)$.
Assume floating-point arithmetic in the normal range, and let $\gamma_L$, $\gamma_R$, and $\gamma_q$ be componentwise dot-product error constants \cite{Higham2002} for the left lift, the right lift, and the contraction over the $q$ columns.
\begin{itemize}
\item[(a)] Lifting both factors in one step and then contracting gives a computed readout $\widehat\zeta_F$ with
\begin{equation}
\label{eq:round-factor}
\frac{|\widehat\zeta_F-\zeta|}{|\zeta|}\le\frac{(1+\gamma_L\mu_L)(1+\gamma_R\mu_R)(1+\gamma_q)-1}{\rho}.
\end{equation}
\item[(b)] Forming the dense seed $PQ^{*}$ in working precision introduces, through this formation alone, an error $\Delta B$ with $|w_L^{*}\Delta Bw_R|/|\zeta|\le \gamma_q\mu_L\mu_R/\rho$, even if all subsequent operations are exact.
\end{itemize}
Both inequalities are upper bounds, and \cref{ex:binary64} attains the order of the dense-formation bound.
\end{theorem}

\begin{proof}
Under the standard floating-point model with unit roundoff $u$ \cite[Chapter~3]{Higham2002}, each dot product satisfies $|\mathrm{fl}(a^{*}b)-a^{*}b|\le\gamma|a|^{T}|b|$ for an appropriate constant $\gamma$ ($\gamma_L,\gamma_R,\gamma_q$ for the left lift, right lift, and $q$-column contraction).
For (a), single-step lifting gives $|\widehat x-x|\le\gamma_L|w_L|^{T}|P|$ and $|\widehat y-y|\le\gamma_R|w_R|^{T}|Q|$ entrywise, so taking Euclidean norms yields $\|\widehat x-x\|_2\le\gamma_L\mu_L\|x\|_2$ and $\|\widehat y-y\|_2\le\gamma_R\mu_R\|y\|_2$ (hence $\|\widehat x\|_2\le(1+\gamma_L\mu_L)\|x\|_2$ and $\|\widehat y\|_2\le(1+\gamma_R\mu_R)\|y\|_2$).
The final contraction returns $\widehat\zeta_F=\widehat x\widehat y^{*}+e$ with $|e|\le\gamma_q\|\widehat x\|_2\|\widehat y\|_2$ by Cauchy--Schwarz; expanding $\widehat x\widehat y^{*}-xy^{*}=(\widehat x-x)y^{*}+x(\widehat y-y)^{*}+(\widehat x-x)(\widehat y-y)^{*}$, applying Cauchy--Schwarz to each term, and dividing by $|\zeta|=\rho\|x\|_2\|y\|_2$ proves \cref{eq:round-factor}.
For (b), forming $PQ^{*}$ entrywise gives $|\Delta B|\le\gamma_q|P|\,|Q|^{T}$, and Cauchy--Schwarz yields $|w_L^{*}\Delta Bw_R|\le\gamma_q\bigl(|w_L|^{T}|P|\bigr)\bigl(|Q|^{T}|w_R|\bigr)\le\gamma_q\bigl\||w_L|^{T}|P|\bigr\|_2\bigl\||w_R|^{T}|Q|\bigr\|_2=(\gamma_q\mu_L\mu_R/\rho)|\zeta|$.
\end{proof}
To first order, \cref{eq:round-factor} contains $\gamma_L\mu_L+\gamma_R\mu_R+\gamma_q$, whereas the formation bound contains the product $\gamma_q\mu_L\mu_R$, both divided by $\rho$.
When both lifts amplify, the dense route can therefore lose all relative accuracy in a readout that the factored route keeps, and the next example attains the order of the formation bound.

\begin{example}[Sharpness of the dense-formation loss in binary64]
\label{ex:binary64}
Let $m_0=2^{27}$ and $\delta=1/m_0$, and take a front with one eliminated and four retained unknowns: $w=m_0(1,-1,0,0)^{T}$, $D=1/m_0$, $E=C^{T}=-w^{T}/m_0$, and $H=I+ww^{T}/m_0$, so $X=-w^{T}$, $Y=-w$, and $S=I$.
One unit-weight experiment with drive $\varphi=(1,1+\delta,1,1+\delta)^{T}$, $\Rp=I$, and observation $\varphi+\psi$ for $\psi=(1,1+\delta,-1,-1-\delta)^{T}$ ($\psi^{T}\varphi=0$) yields $\alpha=1$, residual $-\psi$, and $B=\psi\varphi^{T}/\Dobs$; since the positive scalar $\Dobs$ cancels in relative errors, we omit $1/\Dobs$ below.
The derivative with respect to $D$ is $Y^{*}BX^{*}=(w^{T}\psi)(w^{T}\varphi)=1$, with both lifted values $-m_0\delta=-1$, which the factored route computes exactly.
The dense route instead stores the binary64 rounded value $\RN((1+\delta)^{2})=1+2\delta$ in entry $(2,2)$ (since $\delta^{2}=2^{-54}<\tfrac12\mathrm{ulp}(1+2\delta)$) and all other entries exactly, giving $w^{T}\widehat Bw=m_0^{2}(1-2(1+\delta)+(1+2\delta))=0$---a $100\%$ relative error even if all later operations are exact (verified in the supplementary materials).
\end{example}

An analogous exact-integer storage-rounding comparison on two archived high-amplification acoustic fronts is documented in the supplementary materials.

\subsection{Selective factor routing}
\label{sec:closure}
\label{sec:defects}

By \cref{thm:round}, factors are worth their cost where lifts amplify, and elimination screens for such fronts with the score $s_v=\max(\|X_v\|_{\max},\|Y_v\|_{\max})$.
Front $v$ is flagged if $s_v>\tau$, with default $\tau=10^{3}$ varied in \cref{sec:closure-exp}; $s_v$ serves as a cheap screening proxy for large lifts.
\Cref{alg:porter} carries the factor pair $(P_v,Q_v)$ through the ancestor closure $\RR$ of the flagged set $\mathcal{F}_\tau$, reads owned entries as $\Real\tr\bigl(\widetilde P_v^{*}(\partial O_v/\partial\theta_k)\widetilde Q_v\bigr)$ without forming $\widetilde P_v\widetilde Q_v^{*}$, and forms $B_w=P_wQ_w^{*}$ at each exit $w\in\partial\RR$, below which root contraction resumes.
All ancestors of a flagged front enter $\RR$ because a rounded dense seed cannot restore correlations across source columns.
By \cref{thm:exact}(d), this selective routing returns the exact gradient $g$ for every $\tau\ge0$, while \cref{thm:work}(c) bounds its $q$-dependent work by \cref{eq:closure-work} with $n_{\mathrm{flag}}=|\mathcal{F}_\tau|$.
Because floating-point elimination also perturbs the transfers, Schur contributions, and root inverse, the following corollary isolates the error floor that no closure can remove.

\begin{corollary}[Invariance of the forward error floor]
\label{cor:floor}
Under \cref{asm:structure,asm:smooth}, fix the computed transfers, root inverse, and data sensitivity of forward elimination, and let $g_{\mathrm{tree}}$ be the exact reverse sweep on those computed quantities.
Then $g_{\mathrm{tree}}$ does not depend on $\tau$ or $\RR$; hence in the splitting
\begin{equation}
\label{eq:error-split}
\widehat g-\nabla_\theta\Phi=\bigl(\widehat g-g_{\mathrm{tree}}\bigr)+\bigl(g_{\mathrm{tree}}-\nabla_\theta\Phi\bigr),
\end{equation}
selective routing affects only the reverse-representation error $\widehat g-g_{\mathrm{tree}}$, whereas the forward contribution $g_{\mathrm{tree}}-\nabla_\theta\Phi$ acts as an invariant error floor.
\end{corollary}

The corollary follows immediately because \cref{thm:exact}(d) holds for arbitrary transfers.
Full forward and reverse defect-splitting identities appear in the supplementary materials; in particular, forward elimination defects also enter the gradient through the computed transfers, so an accurate port response $Z$ does not certify an accurate gradient (\cref{sec:closure-exp,sec:limits}).

\begin{remark}[Fronts of positive definite problems]
\label{rem:spd}
For the real SPD electrode matrices, $Y_v=X_v^{T}$, $L_v=V_v^{T}$, and $D_v\succ0$, so Cholesky elimination needs no pivoting.
With $H_v^{\mathrm{full}}$ the trailing block of the full positive definite Schur complement on $\EE_v\cup\CC_v$ (needed because at nonroot nodes $(O_v)_{\CC_v\CC_v}=0$, so the multifrontal update matrix satisfies $H_v=\sum_jJ_{vj}S_jJ_{vj}^{T}\preceq0$), we have $\bigl\|D_v^{1/2}X_v(H_v^{\mathrm{full}})^{-1/2}\bigr\|_2<1$.
This energy-norm contraction motivates omitting the closure for SPD fronts (\cref{sec:eit}).
\end{remark}

\section{Numerical experiments}
\label{sec:experiments}

The experiments test the claims of \cref{sec:tree,sec:cost,sec:risk} in order and then run complete inversions for both model problems.

\subsection{Setup, test settings, and baselines}
\label{sec:setup}

All primary GPU timings use a single GPU software stack (CUDA 13.0 and cuDSS; exact library versions and storage-padding conventions in the supplementary materials) on NVIDIA A100 and H100 80GB GPUs.
Elimination uses complex128 (ultrasound) and float64 (electrode) arithmetic, nested-dissection leaf size 12 (8191 nodes on $801^2$), and default threshold $\tau=10^{3}$.

Three test settings serve distinct roles.
(i) The strict ultrasound model of \cref{sec:models} (mass-averaged off-diagonal entries, exact source-scale projection; verified up to $801^2$ in \cref{sec:agreement}) and the real SPD electrode model verify off-diagonal parameter blocks, with the electrode model timed at full scale.
(ii) The explicit matrix family $A+\diag(\theta)$, with $A$ from the ultrasound model, gives the fixed-state timings of \cref{sec:crossover}.
(iii) The benchmark setting of \cite{Ali2024} (single-precision observations, filtered gradients, a shared last-write rule for co-located receivers so exactness holds for this discrete loss, and diagonal gradient readout) gives the complete ultrasound inversions.
Full nine-point readout on the $801^2$ water state adds 8.9\% to eager query time at unchanged memory (matching a refined cuDSS reference to $\sim10^{-10}$; details in the supplementary materials), whereas volume-field readout scales ninefold.

For the complex non-Hermitian matrices, Direct-Adjoint (cuDSS) computes one sparse LU factorization of $A$ per update and obtains the adjoint fields via conjugate-transpose solves with the same factors (agreeing with a separate factorization of $A^{*}$ to $\le2.9\times10^{-13}$ on KCI update 1), processing sources in batches of $\min(128,n_s)$ columns; Response-Block (cuDSS) reuses the same factorization to form $U$ and $\Psi$ of \cref{sec:adjoint}.
\STExp executes depth-grouped batched FP64 Tensor-core lifts on global-indexed volume arrays (implementation details in the supplementary materials).
For the electrode model, Direct-Adjoint (cuDSS-SPD) uses one Cholesky factorization and the reciprocal electrode fields.
On a $257^2$, 32-port Helmholtz test, our cuDSS port of APF \cite{LinWangHsu2022,LiLinHsu2024} takes 1.17~s in numeric time against 10.0~ms for \PORTER due to $\Theta(N/b)$ parameter batching (full tables in the supplementary materials).

Four timing boundaries appear below: \emph{query time} is one call of \cref{alg:porter} on a fixed state; \emph{core time} $\Tcore$ sums assembly, factor (elimination and root inverse), and post (loss, reverse sweep, Born pass, and update) over a complete inversion; \emph{loop time} adds outer-optimizer overhead (L-BFGS and total variation in \cref{sec:eit}) to $\Tcore$; and \emph{process time} runs from process start to exit.
Compared methods ran sequentially on the same GPU, reporting medians over repetitions averaged over cases; hardware counters come from Nsight Compute replay runs in separate processes (counting conventions in the supplementary materials).

\subsection{Agreement with independent references}
\label{sec:agreement}

\begin{figure}[tbhp]
\centering
\includegraphics[width=0.90\textwidth]{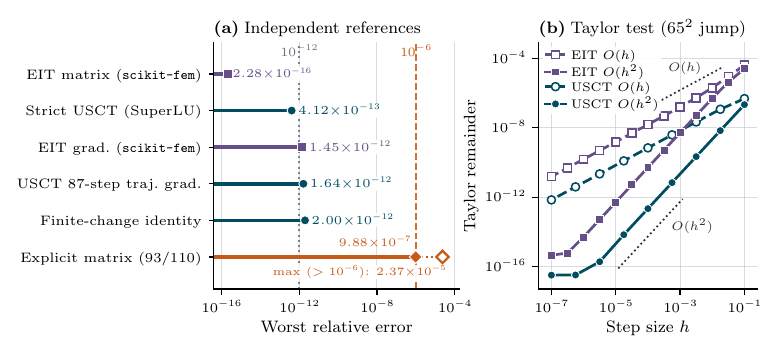}
\caption{Agreement with independent references.
(a) Worst relative errors against scikit-fem (electrode matrix and gradient), SciPy SuperLU (nine fixed ultrasound states, also with full closure), an independent direct adjoint (two 87-update trajectories), independent loss differences (finite-change identity), and cuDSS (solid diamond: 93 of 110 explicit-matrix configurations below the $10^{-6}$ target; hollow diamond: largest error among the seven states exceeding $10^{-6}$, \cref{sec:limits}); vertical lines mark $10^{-12}$ (dotted reference) and the $10^{-6}$ stress target (dashed).
(b) First- and second-order Taylor remainders on a $65^2$ grid with a jump in the medium, for a perturbation step size $h$ along a fixed direction $\delta\theta$; dotted lines mark slopes 1 and 2.}
\label{fig:verify}
\end{figure}

All checks match independent references to near double precision on small grids and meet a $10^{-6}$ target on 93 of 110 explicit-matrix stress configurations up to $2048^2$ (\cref{fig:verify}(a)).
On the strict ultrasound model, nine fixed states ($17^2$ to $65^2$, identical under full closure) agree with SciPy SuperLU to at most $4.12\times10^{-13}$, and along two 87-update $801^2$ trajectories (128 sources, complex128 projected steepest descent with Armijo backtracking) initial gradients match an independent cuDSS adjoint to at most $1.64\times10^{-12}$ and final sound speeds agree to $1.535\times10^{-4}$ and $1.135\times10^{-4}$~m/s (RMS).
The finite-change identity closes to $2.00\times10^{-12}$ across 105 signed front contributions, while the 17 explicit-matrix records above $10^{-6}$ comprise seven distinct high-frequency states (worst error $2.37\times10^{-5}$, hollow diamond in \cref{fig:verify}(a)) and ten repeated diagnostics analyzed in \cref{sec:limits}.
Second-order Taylor remainders (\cref{fig:verify}(b)) confirm the discrete derivatives of both models, with median slope 2.0004 over 405 ultrasound points and slopes 1.984--2.001 over 585 electrode points.

\subsection{Source count, crossovers, and growth with grid size}
\label{sec:crossover}

\begin{figure}[tbhp]
\centering
\includegraphics[width=0.90\textwidth]{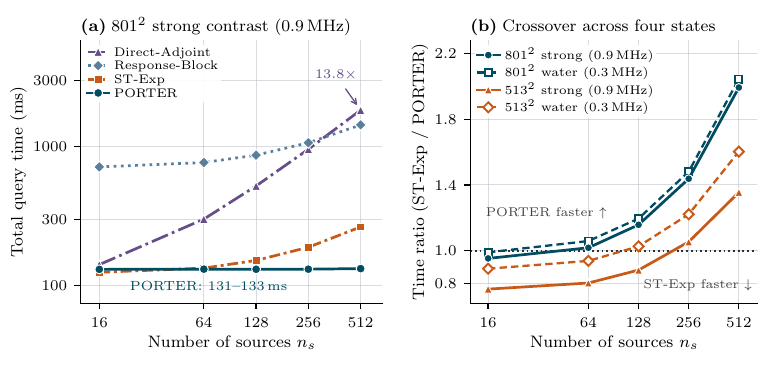}
\caption{Fixed-state query time against the number of sources (512 ports, eager execution, Born pass included, medians of five warm queries); both cuDSS baselines use a single LU factorization.
(a) Four methods on the $801^2$ strong-contrast state at 0.9~MHz, where only \PORTER stays flat.
(b) Ratio \STExp/\PORTER on four states, with color marking the grid and line style the medium (solid: strong contrast, 0.9~MHz; dashed: water, 0.3~MHz), and a reference line at 1.}
\label{fig:queries}
\end{figure}

The time of \PORTER is nearly flat in the number of sources, whereas the times of all baselines grow with it (\cref{fig:queries}).
From 16 to 512 sources, \PORTER rises by at most 3.0\% across the four tested states, while Direct-Adjoint grows nearly linearly with source count, widening from 1.08 times at 16 sources on the $801^2$ strong-contrast state (142 against 131~ms) to 9.1--13.8 times at 512 sources.
Its single LU factorization is shared across sources, so this gap tracks the per-source forward and adjoint solves and volume contractions of \cref{sec:adjoint}.
Against \STExp, the elapsed-time crossover lies between 16 and 64 sources on $801^2$ and between 64 and 256 sources on $513^2$.
Eager launch overhead compresses ratios on $801^2$ and shifts the $513^2$ crossover to more sources; with CUDA Graphs at 512 sources, \STExp is 2.31 and 2.48 times slower than \PORTER on the $513^2$ and $801^2$ strong-contrast states.

\begin{figure}[tbhp]
\centering
\includegraphics[width=0.90\textwidth]{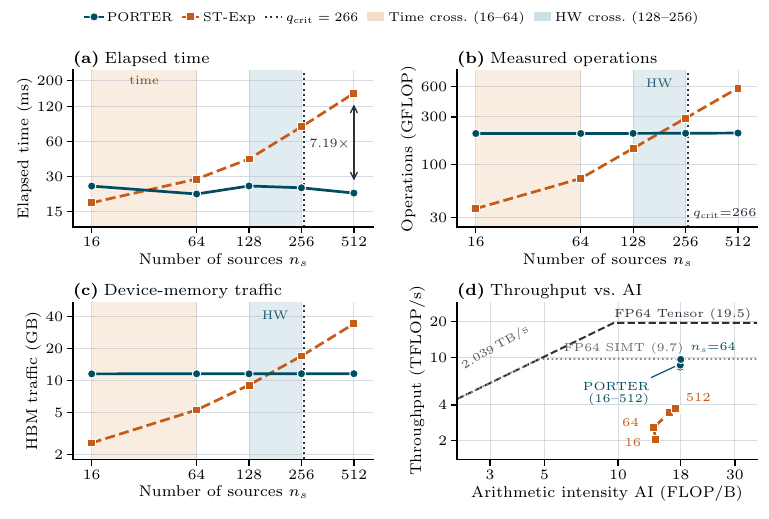}
\caption{Crossover between \PORTER and \STExp for the pure gradient, without the Born pass ($801^2$ water state, 0.3~MHz, 512 receivers): (a) elapsed time, (b) operation count, (c) \HBM traffic, (d) throughput against \AI.
The vertical line marks $\qcrit$, and shaded bands mark the sampled hardware and elapsed-time crossovers.
The ratio 7.19 in (a), at 512 sources, exceeds those of \cref{fig:queries}(b), whose times include the shared factor stage and the Born pass.
Times are medians of seven repetitions, and counters come from replay runs.}
\label{fig:crossover}
\end{figure}

For the pure gradient on the $801^2$ water state with 512 receivers, the crossover with \STExp shifts to fewer sources across the three levels of \cref{rem:gemm} (\cref{fig:crossover}).
\Cref{prop:switch} with $\RR=\emptyset$ places the logical arithmetic crossover at $\qcrit=266$ columns ($\mathcal{D}=27.45\times10^{9}$, $\beta=1.034\times10^{8}$).
Rounding tile dimensions up to multiples of 32 in \STExp's lifted kernels multiplies logical front work by 1.365 (and doubles it again at 16 columns), shifting both measured operation counts and high-bandwidth memory (\HBM) traffic to cross at 128 to 256 sources; a tile-padding model in the supplementary materials reproduces the measured Tensor-core counts exactly.
By \cref{eq:throughput-ratio}, throughput then moves the elapsed-time crossover to 16--64 sources: at 64 sources, \STExp performs 64.4\% fewer operations (and moves 54.3\% fewer bytes) yet runs at 26.4\% of \PORTER's throughput (2.57 against 9.72~TFLOP/s), making it 34.5\% slower.
At 512 sources, the two effects reinforce each other: \STExp runs 7.19 times slower as 2.81 times as many measured hardware operations (1.91 times logical work and 2.95 times \HBM traffic) at 2.56 times lower throughput (3.76 against 9.64~TFLOP/s), while root contraction sustains about 18~FLOP/B at every tested source count.

Over the tested range, the query time grows more slowly than $N^{3/2}$ and depends only weakly on the number of ports (curves in the supplementary materials).
From $1025^2$ to $2048^2$ grids with 128 ring ports at 0.15~MHz, it grows from 149 to 668~ms, a five-point log--log least-squares slope of 1.04 in $N$ against 1.39 for the structural operation count, and on the $801^2$ grid 32 to 512 ports change it by a factor of 1.17.
Over this finite range, GPU occupancy and front growth from 1600 to 3136 keep the observed scaling sub-$N^{3/2}$ in the pre-asymptotic regime.

\subsection{Selective closure at high frequency}
\label{sec:closure-exp}

\begin{figure}[tbhp]
\centering
\includegraphics[width=0.94\textwidth]{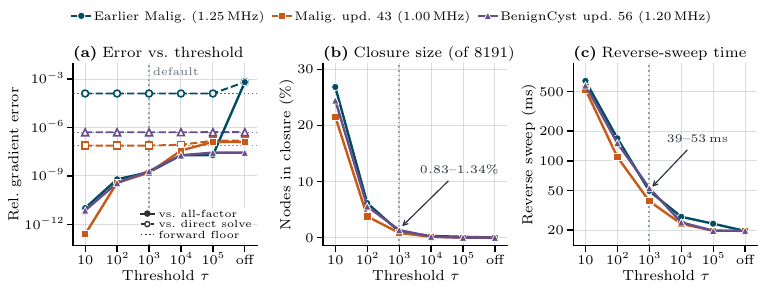}
\caption{Selective closure on three high-frequency states ($801^2$, 512 sources).
(a) Relative gradient error against the all-factor route (solid) and an independent direct solve (dashed), with the forward-elimination floors marked by horizontal dotted lines; (b) closure fraction of the 8191 nodes; (c) warm reverse-sweep time.}
\label{fig:closure}
\end{figure}

A closure with about 1\% of the fronts reduces the reverse-representation error to about $2\times10^{-9}$, by more than five orders of magnitude on the hardest state, while leaving the forward-elimination error unchanged (\cref{fig:closure}).
On the archived state, where the reverse-representation error is largest, the closure still lowers the total gradient error by a factor of 5.1, from $6.515\times10^{-4}$ to $1.275\times10^{-4}$ (\cref{tab:limits}).
The three states ($801^2$, 512 sources) are an archived state extracted from an earlier 1.25~MHz Malignancy trajectory (511 distinct ports), update 43 of Malignancy (1.00~MHz), and update 56 of BenignCyst (1.20~MHz) from the two clinical KCI cases of \cref{sec:usct}, with peak scores $s_v$ of $3.00\times10^{5}$, $3.12\times10^{4}$, and $1.39\times10^{4}$.
For fixed matrix, ports, and root seed, we varied $\tau$ over the decades from 10 to $10^{5}$ and compared each run with the all-factor route on the same tree (a proxy for $\widehat g-g_{\mathrm{tree}}$ by \cref{cor:floor}) and with an independent direct solve of the original matrix (measuring the total error).
The threshold $\tau=10^{3}$ sits at a knee, flagging 0.83\% to 1.34\% of the 8191 nodes: a looser $\tau=10^{4}$ leaves the reverse-representation error roughly an order of magnitude larger, whereas $\tau=10$ expands the closure to about a quarter of the tree without reducing total error.

In complete 180-update KCI inversions, the rule triggers in 106 of the 360 updates (101 during the first 60 zero-attenuation updates at 0.30--1.25~MHz, before attenuation updates damp interior near-resonances).
In separate paired runs of three warm repeats on A100 (distinct from \cref{tab:usct}), selective routing adds 4.2\% to warm core time (3.85\% and 4.54\% per case; 4.7\%--6.7\% on the cold first run), with zero repeat drift and final sound-speed differences of about 0.003~m/s (per-case ranges and update traces in the supplementary materials).
Across these runs, $\tau=10^{3}$ provides a practical default that guards against reverse-sweep cancellation at low cost.

\subsection{Forward elimination and the accuracy limit}
\label{sec:limits}

\Cref{tab:limits} confirms \cref{cor:floor}: in the upper part, total error is essentially identical for $\tau=10^{3}$ and the all-factor route, isolating the forward contribution $g_{\mathrm{tree}}-\nabla_\theta\Phi$ of \cref{eq:error-split}.
In the lower part, the explicit stress suite maps the accuracy boundary of port-preserving elimination: seven distinct high-frequency states exceed the $10^{-6}$ gradient target (including one with no flagged fronts at $\tau=10^{3}$, $\max_v s_v=192$), attaining response errors at most $2.40\times10^{-7}$ and gradient errors between $2.03\times10^{-6}$ and $2.37\times10^{-5}$.

This accuracy floor arises from element growth and local backward instability \cite{Higham2002} in forward elimination when delayed pivoting across fronts is prohibited (\cref{asm:pivots}(iii)), which intra-front pivoting does not remove; the archived KCI state's response error ($3.983\times10^{-5}$) reflects the same mechanism.
Direct evidence comes from lifting \PORTER's computed factors back to full-domain fields: whereas the same lifting check attains $4.7\times10^{-15}$ (forward) and $5.8\times10^{-15}$ (adjoint) residuals on a well-conditioned $65^2$ state, it yields full-matrix residuals of $5.28\times10^{-7}$ and $1.03\times10^{-6}$ on the $2048^2$ state ($1.6\times10^{-8}$--$6.0\times10^{-7}$ on the three zero-attenuation $801^2$ states), four to five orders of magnitude above $\hat\kappa_2(A)\varepsilon_{\mathrm{mach}}$.
Control checks on these states rule out ill-conditioning, reference inaccuracy, and reverse-sweep rounding: estimated condition numbers satisfy $\hat\kappa_2(A)\in[1.83\times10^{4},4.80\times10^{4}]$ ($\hat\kappa_2(A)\varepsilon_{\mathrm{mach}}\le1.1\times10^{-11}$), two steps of iterative refinement drive cuDSS~1.0 residuals to $(2.5\text{--}6.6)\times10^{-15}$ while shifting the reference gradient by at most $9.1\times10^{-11}$, and flagging all 131\,071 fronts leaves every error unchanged (at 45 times the query time).
Full lifted-residual tables and the other six above-threshold states appear in the supplementary materials; the two parts of \cref{tab:limits} use different settings and gradient quantities.

\begin{table}[tbhp]
\centering
\caption{Forward-elimination accuracy limits (all entries are relative errors \RelErr).
Upper: physical gradient against an independent direct solve, 512 sources (archived state: 511 distinct ports; Response \RelErr depends only on forward elimination and is identical for all $\tau$).
Lower: explicit setting against cuDSS (all 128 sources) for the above-threshold state with the largest gradient error (target $10^{-6}$); PPW is points per wavelength.}
\label{tab:limits}
\footnotesize
\setlength{\tabcolsep}{3pt}
\begin{tabular}{@{}llrrrr@{}}
\toprule
\multicolumn{6}{@{}l}{\emph{Physical gradient, benchmark setting, $801^2$}}\\
 & & \multicolumn{3}{c}{Gradient \RelErr} & Response\\
\cmidrule(lr){3-5}
State & $f$ (MHz) & off & $\tau=10^{3}$ & all-factor & \RelErr\\
\midrule
Malignancy (archived) & 1.25 & $6.515\times10^{-4}$ & $1.275\times10^{-4}$ & $1.275\times10^{-4}$ & $3.983\times10^{-5}$\\
Malignancy, update 43 & 1.00 & $1.521\times10^{-7}$ & $7.624\times10^{-8}$ & $7.623\times10^{-8}$ & $1.673\times10^{-8}$\\
BenignCyst, update 56 & 1.20 & $5.091\times10^{-7}$ & $5.078\times10^{-7}$ & $5.078\times10^{-7}$ & $1.845\times10^{-7}$\\
\midrule
\multicolumn{6}{@{}l}{\emph{Explicit matrix setting, diagonal matrix derivatives (\RelErr)}}\\
State & $f$ (MHz) & Grid, ports & Response & Gradient & Born\\
\midrule
ring, const.\ PPW & 1.204 & $2048^2$, 128 & $2.40\times10^{-7}$ & $2.37\times10^{-5}$ & $1.99\times10^{-6}$\\
\quad all flagged & & & $2.40\times10^{-7}$ & $2.37\times10^{-5}$ & $1.99\times10^{-6}$\\
\quad pivoting, min.\ of 4 & & & $3.28\times10^{-7}$ & $3.44\times10^{-5}$ & $2.57\times10^{-6}$\\
\quad pivoting, max.\ of 4 & & & $1.32\times10^{-6}$ & $1.99\times10^{-4}$ & $9.51\times10^{-6}$\\
\bottomrule
\end{tabular}
\end{table}


\subsection{Complete ultrasound inversions}
\label{sec:usct}

In paired complete inversions on an $801^2$ grid under the benchmark setting, \PORTER is the fastest method in every group, and its lead grows with the number of sources (\cref{tab:usct}).
On the KCI cases, its factor of 19.7 over Direct-Adjoint splits into 8.27 from same-tree lifting without volume solves (Direct-Adjoint over \STExp) and 2.38 from root contraction itself (\STExp over \PORTER).
With 1024 simulated sources, the factor of 32.7 splits into 9.31 and 3.52.
The KCI cases, Malignancy and BenignCyst, have 512 channels on 511 and 512 distinct ports, respectively; the simulated group comprises four phantoms from the 2D NBP dataset \cite{NBPdata} (generated via the 3D stochastic breast-phantom model of \cite{LiVillaParkAnastasio2022}) and four from OpenBreastUS \cite{OpenBreastUS2025}, with 1024 receivers and 128 or 1024 sources.
The outer iteration, nonlinear conjugate gradients with a Born-response step length and a low-pass filtered gradient, performs three sound-speed updates per frequency.
The KCI inversions start from 1480~m/s and zero attenuation, sweeping 20 frequencies (0.30 to 1.25~MHz) for sound speed before sweeping 20 interleaved frequencies (0.325 to 1.275~MHz) for sound speed and attenuation (180 updates total); the simulated inversions sweep 29 frequencies from 0.3 to 1.0~MHz (87 updates).
The simulated inversions start from a straight-ray group-delay model on a $32^2$ grid (computed from observations alone), avoiding local minima encountered when starting from a uniform 1500~m/s background (supplementary materials).
Every run executes the fixed update schedule, measuring wall time per inversion step at matched reconstruction quality.

On the KCI cases, Direct-Adjoint spends only 13.2 of its 333.1~s (4.0\%) in LU factorization, and the rest in three 512-RHS solve batches: forward solves (103.2~s in factor) plus conjugate transpose adjoint solves, Born forward solves, and volume contractions (216.2~s in post).
By contrast, \STExp performs no full-volume solves---port predictions come from $G\Qp$, the Born response from one $n_s$-independent upward $\dot S$ pass, and only the $2n_s$-column reverse lifts remain in its 31.4~s post stage (sharing the 8.4~s factor stage with \PORTER).
Of the 292.8~s separating Direct-Adjoint from \STExp, factorization accounts for 4.8~s (1.6\%), whereas replacing forward, adjoint, and Born solves accounts for 103.2~s (35.2\%) and 184.8~s (63.1\%).
Response-Block spends 103.2~s in forward solves and 104.1~s in conjugate transpose receiver solves, showing that conjugate-transpose mode adds minimal overhead.
Because Response-Block computes all 1024 receiver responses regardless of $n_s$, it trails Direct-Adjoint at 128 sources; at 1024 sources Direct-Adjoint runs $3n_s=3072$ solves per update against $n_s+n_r=2048$ for Response-Block, which replaces adjoint and Born solves by dense products with $\Psi$ (cutting post from 208.9 to 59.4~s).
A contracted variant sharing the exact \STExp runtime path took 17.0 against 16.9~s, indicating that the 2.38-fold gain comes from root contraction itself.
Including cold setup and capture, end-to-end KCI requests remain 14.8 times faster (23.1 against 341.2~s; breakdown in the supplementary materials).
In complete 180-update KCI process times on A100 (including preprocessing and output), \PORTER finishes in about 25~s (24.8~s mean), versus about 43~min for the GPU-accelerated Block-LU code \cite{Ali2024} and 7.3~min for our GPU-resident separator-direct baseline (supplementary materials).

\begin{table}[tb]
\centering
\caption{Complete ultrasound inversions on an $801^2$ grid, benchmark setting, A100 (H100 times in \cref{tab:hardware}; per-repetition spreads in the supplementary materials).
$\Tcore$ includes assembly; Ratio is relative to \PORTER on the same cases; End RMSE is the largest final sound-speed difference from \PORTER over paired runs.
Factor includes forward solves for both cuDSS baselines and receiver solves for Response-Block.}
\label{tab:usct}
\footnotesize
\setlength{\tabcolsep}{4pt}
\begin{tabular}{@{}lrrrrr@{}}
\toprule
Method & $\Tcore$ (s) & Factor (s) & Post (s) & Ratio & End RMSE (m/s)\\
\midrule
\multicolumn{6}{@{}l}{\emph{KCI, 512 channels, 180 updates, 2 cases}}\\
\PORTER & 16.945 & 8.422 & 8.113 & 1.000 & ---\\
\STExp & 40.254 & 8.394 & 31.440 & 2.376 & 0.0033\\
Response-Block & 258.124 & 220.741 & 36.968 & 15.233 & 0.0059\\
Direct-Adjoint & 333.097 & 116.500 & 216.203 & 19.658 & 0.0047\\
\addlinespace
\multicolumn{6}{@{}l}{\emph{Simulated, 128 sources, 87 updates, 8 cases}}\\
\PORTER & 9.500 & 4.525 & 4.782 & 1.000 & ---\\
\STExp & 10.545 & 4.520 & 5.825 & 1.110 & 0.4937\\
Response-Block & 129.434 & 119.552 & 9.682 & 13.624 & 0.0606\\
Direct-Adjoint & 45.370 & 18.916 & 26.260 & 4.776 & 0.0606\\
\addlinespace
\multicolumn{6}{@{}l}{\emph{Simulated, 1024 sources, 87 updates, 8 cases}}\\
\PORTER & 9.635 & 4.525 & 4.917 & 1.000 & ---\\
\STExp & 33.870 & 4.520 & 29.087 & 3.515 & 0.0727\\
Response-Block & 266.573 & 206.888 & 59.428 & 27.668 & 0.1623\\
Direct-Adjoint & 315.265 & 106.113 & 208.908 & 32.721 & 0.1640\\
\bottomrule
\end{tabular}
\end{table}

Raising the number of sources from 128 to 1024 increases the mean core time of \PORTER over the eight cases by 1.4\% on A100 and 0.5\% on H100, whereas the Direct-Adjoint time grows 6.95-fold, nearly in proportion to its per-source solves.
On the finer $1025^2$ and $1537^2$ grids with 1024 sources (evaluated on two representative phantoms), Direct-Adjoint is 33.3 and 33.6 times slower than \PORTER; the curves and time ranges are in the supplementary materials.

\begin{figure}[tbhp]
\centering
\includegraphics[width=0.88\textwidth]{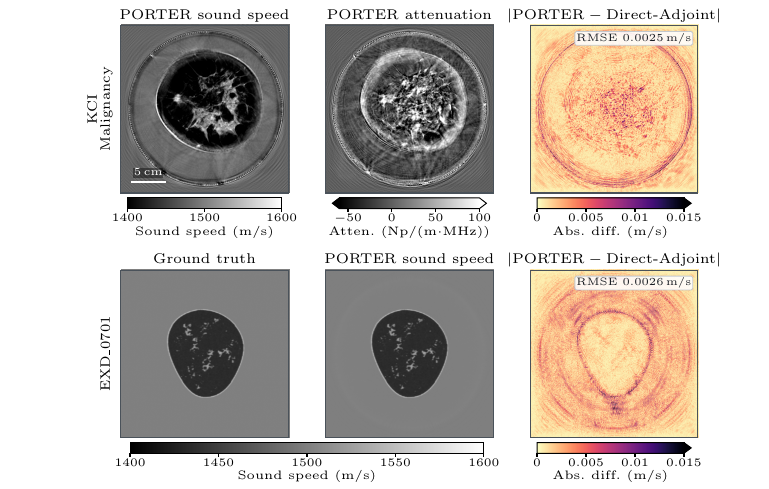}
\caption{Reconstructions on an $801^2$ grid.
Top: KCI Malignancy after 180 updates with 512 channels, showing \PORTER sound speed, \PORTER attenuation, and the absolute sound-speed difference from Direct-Adjoint.
Bottom: OpenBreastUS case EXD\_0701 after 87 updates with 1024 sources from the ray-based initial model, showing ground truth, \PORTER sound speed, and the same difference.
Over the paired repetitions, the root-mean-square value of this difference lies between 0.0016 and 0.0025~m/s (top) and between 0.0022 and 0.0026~m/s (bottom).
Attenuation is shown as $10^{6}a_j$ in Np/(m$\cdot$MHz) and, as in \cite{Ali2024}, is not constrained to be nonnegative.}
\label{fig:recon}
\end{figure}

The choice of gradient method barely changes the reconstruction: on the KCI cases, the final sound speeds of all methods differ from that of \PORTER by at most 0.0059~m/s in root-mean-square value (\cref{fig:recon}), and on the simulated cases the mean foreground errors of all methods agree to within 0.004~m/s.
The largest end difference, 0.49~m/s, belongs to \STExp on one OpenBreastUS case with 128 sources (reflecting sensitivity of the nonconvex conjugate-gradient trajectory to small high-frequency step differences), while the mean foreground error of that group changes by only 0.005~m/s.
From the ray-based model, \PORTER reaches a mean foreground error of about 5.6~m/s and a mean structural similarity of about 0.97 over the eight cases, for 128 to 1024 sources and on all three grids.
Here the foreground is the largest hole-filled connected component of the thresholded ground truth.

\subsection{Data movement and memory in complete inversions}
\label{sec:hardware}

Moving from A100 to H100 cuts \PORTER's core time by 45.2\% with nearly unchanged device-memory traffic ($-1.2\%$), raising effective bandwidth from 0.636 to 1.146~TB/s in line with H100's higher memory bandwidth and FP64 throughput (\cref{tab:hardware}).
For both cuDSS baselines, time tracks memory traffic: on A100, Direct-Adjoint moves 20.2 times and Response-Block 14.3 times the bytes of \PORTER (for 19.7 and 15.2 times its core time), streaming 1203~GB on update 4 (350~kHz) even though its 512 forward and 512 adjoint fields occupy only 10.5~GB (a characteristic of cuDSS's multi-RHS triangular solves, while \STExp supplies the same-tree reference; pruning details in the supplementary materials).
Update-4 hardware counters (roofline in the supplementary materials) attribute the 18.1-fold time of Direct-Adjoint to 2.19 times as many operations at 8.24 times lower throughput.

\PORTER's peak memory stays near 19~GiB at every source count and is the lowest at 1024 sources, whereas baseline peaks grow with their source-sized blocks---that of \STExp from 42.3~GiB on KCI to 53.5~GiB on the two 1024-source cases (59.0~GiB mean, 75.6~GiB max across all eight); at 512 channels, Direct-Adjoint and Response-Block peak 2.4 and 1.1~GiB lower.

\begin{table}[tbhp]
\centering
\caption{Core time, device-memory traffic (\HBM), and process peak memory (NVML) for 180-update KCI inversions, mean over the two cases (measurement details in the supplementary materials).
The last column is the A100 peak, mean over two simulated cases with 1024 sources.}
\label{tab:hardware}
\footnotesize
\setlength{\tabcolsep}{4pt}
\begin{tabular}{@{}lrrrrrrr@{}}
\toprule
 & \multicolumn{2}{c}{$\Tcore$ (s)} & \multicolumn{2}{c}{\HBM (TB)} & \multicolumn{2}{c}{Peak mem.\ (GiB)} & 1024 sources\\
\cmidrule(lr){2-3}\cmidrule(lr){4-5}\cmidrule(lr){6-7}\cmidrule(l){8-8}
Method & A100 & H100 & A100 & H100 & A100 & H100 & A100 (GiB)\\
\midrule
\PORTER & 16.945 & 9.289 & 10.774 & 10.642 & 19.431 & 19.818 & 18.741\\
\STExp & 40.254 & 21.366 & 14.751 & 15.133 & 42.316 & 42.879 & 53.469\\
Response-Block & 258.124 & 137.524 & 154.432 & 149.888 & 18.289 & 18.629 & 28.209\\
Direct-Adjoint & 333.097 & 187.297 & 217.896 & 211.607 & 17.076 & 17.416 & 22.123\\
\bottomrule
\end{tabular}
\end{table}

\subsection{Complete-electrode EIT}
\label{sec:eit}

\begin{figure}[tbhp]
\centering
\includegraphics[width=0.84\textwidth]{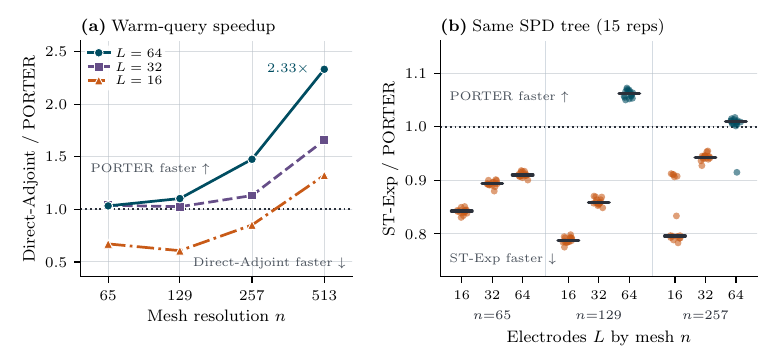}
\caption{Electrode model, real SPD setting, A100.
(a) Mean warm-query ratio Direct-Adjoint (cuDSS-SPD)/\PORTER against $n$ for $L=16$, $32$, $64$ over four phantoms.
(b) Ratio \STExp/\PORTER on the same SPD tree up to $n=257$ (same-tree query timings stop at $n=257$); dots show all 15 repetitions, horizontal lines their medians, and the dotted line is 1.}
\label{fig:eit}
\end{figure}

We next evaluate \PORTER on real SPD finite-element inversions with full stiffness derivatives and at most 63 experiments, where Direct-Adjoint (cuDSS-SPD) already exploits reciprocity via one Cholesky factorization and $L-1$ electrode fields.
Even in this regime, \PORTER overtakes Direct-Adjoint as $n$ and $L$ grow (\cref{fig:eit}(a)): it is faster for every $L$ at $n=513$ and for $L\ge32$ at $n=257$, while Direct-Adjoint stays faster for $L=16$ up to $n=257$ and \PORTER leads by mean ratios of 1.03--1.10 for $L\ge32$ on the two coarsest meshes.
The tests use disk meshes with $n\in\{65,129,257,513\}$, $L\in\{16,32,64\}$, and four phantoms, \PORTER uses the dense reverse sweep throughout (\cref{rem:spd}), and both methods pass the accuracy checks in all 48 configurations, with worst relative errors of $3.52\times10^{-12}$ in the responses and $6.17\times10^{-10}$ in the gradients.

With $L-1\le63$ experiments, all cases sit near or below the ultrasound crossover (\cref{sec:crossover}).
On the same SPD tree (lifting one set of $L-1$ reciprocal fields), \STExp is faster on every tested mesh for $L\le32$ (at most 31 experiments), while at $L=64$ (63 experiments) the two routes stay within 6.2\%---\PORTER ahead by 6.2\% at $n=129$ and 1.0\% at $n=257$ (\cref{fig:eit}(b); \cref{tab:eit} compares \PORTER against Direct-Adjoint at $n=513$).
Accordingly, the speedup over Direct-Adjoint in this regime comes primarily from port-preserving tree elimination.

In complete inversions, loop-time speedup ($\Tcore$ plus L-BFGS and total-variation overhead) grows with $n$ and $L$ to 2.20 times at $n=513$, $L=64$, at virtually identical accuracy (\cref{tab:eit}).
The inversions minimize the loss plus smoothed anisotropic total variation ($\varepsilon_{\mathrm{TV}}=0.03$, $\lambda=10^{-5}$) over $x=\log\sigma$, $\sigma\in[0.01,3.5]$, by projected L-BFGS (memory 15, Armijo line search, up to 800 accepted steps); four of the 88 runs (all at $n=257$, $L=16$) stopped early at tolerance $10^{-9}$ after 693--774 steps, and the rest used all 800.
Including setup (2.06 and 7.46~s for \PORTER against 0.79 and 2.44~s for Direct-Adjoint), \PORTER matches Direct-Adjoint in process time at $n=257$, $L=32$ and reaches 1.48 times faster at $n=513$, $L=64$, breaking even after about 230 steps.
On an earlier A100 stack ($n=257$, 800 steps), an AmgX-preconditioned CG baseline \cite{Naumov2015} is over two orders of magnitude slower on the same GPU (808 and 1629~s versus 6.0~s, due to per-RHS scalar solves; AmgX and PyAMG-PCG \cite{Bell2022PyAMG} details in the supplementary materials).

\begin{table}[!htbp]
\centering
\caption{Complete 800-step electrode inversions on A100 (mean paired loop times excluding setup; Direct-Adjoint/\PORTER ratios, with Process ratios from three cold start-to-exit runs on one phantom).
Across all 44 pairs, relative $L^2$ errors differ by $-0.144$ to $+0.095$ percentage points and final objectives by 0.0141\%.}
\label{tab:eit}
\footnotesize
\setlength{\tabcolsep}{4pt}
\begin{tabular}{@{}lrrrrrr@{}}
\toprule
 & & \multicolumn{2}{c}{Loop time (s)} & \multicolumn{3}{c}{Ratio}\\
\cmidrule(lr){3-4}\cmidrule(l){5-7}
$n$, $L$ & Pairs & \PORTER & Direct-Adjoint & Loop & Core & Process\\
\midrule
257, 16 & 12 & 6.171 & 5.854 & 0.949 & 0.944 & ---\\
257, 32 & 12 & 6.257 & 7.283 & 1.164 & 1.192 & 0.992\\
257, 64 & 12 & 6.502 & 9.693 & 1.491 & 1.557 & ---\\
513, 32 & 4 & 14.276 & 22.384 & 1.568 & 1.614 & ---\\
513, 64 & 4 & 14.523 & 32.014 & 2.204 & 2.292 & 1.484\\
\bottomrule
\end{tabular}
\end{table}

\FloatBarrier
\section{Conclusions}
\label{sec:conclusions}

Reverse-mode differentiation through a port-preserving elimination tree computes exact multi-experiment gradients directly on owned matrix blocks without constructing full-domain volume fields.
Contracting the experiment outer products once at the root removes the experiment count from dense front work: on $801^2$ ultrasound inversions, increasing sources eightfold from 128 to 1024 adds only 1.4\% to core time and keeps peak memory near 19~GiB.
On 512-source clinical USCT inversions, \PORTER runs 19.7 times faster in core time than a GPU sparse direct adjoint (8.27 from avoiding volume solves and 2.38 from root contraction) and finishes end to end in about 25~s on A100 versus 43~min for a public block-LU code.
On simulated cases, the speedup over the direct adjoint grows from 4.8 at 128 sources to 32.7 at 1024, with root contraction contributing a factor of 3.52; on complete-electrode EIT, port-preserving elimination runs up to 2.20 times faster in loop time than a Cholesky adjoint, breaking even on setup after about 230 steps on the finest mesh.
On high-frequency states, selective factor routing through about 1\% of fronts cuts reverse rounding error to near $10^{-9}$ at 4.2\% warm core overhead (4.7\%--6.7\% cold), with $\tau=10^{3}$ at the sweep knee.

Three limitations follow from the analysis and experiments.
Port preservation forbids delayed pivoting across fronts (\cref{asm:pivots}(iii)), and on extreme high-frequency stress states the resulting element growth limits gradient accuracy to $10^{-6}$--$10^{-5}$, where an independent direct solve remains the fallback.
Below the elapsed-time crossover---16--64 sources on $801^2$ ultrasound states and $L\le32$ (at most 31 experiments) in EIT---same-tree expansion is faster than root contraction, whereas at $L=64$ the two routes stay within 6.2\%.
Finally, the cost bounds of \cref{thm:work} and the experiments address two-dimensional problems at fixed frequency, where direct elimination is competitive.

Mitigating forward-elimination element growth via delayed or threshold pivoting across fronts, mixed-precision re-elimination of high-growth fronts, or a residual certificate triggering a direct-adjoint fallback, combining root contraction with compressed fronts, and extending the framework to three-dimensional dissections are directions for future work.

\section*{Code and data availability}
The \PORTER solver source code and usage examples are publicly available at \url{https://github.com/lucian-dw/PORTER}.
The clinical KCI datasets (\texttt{Malignancy.mat}, \texttt{BenignCyst.mat}; IRB No.\ 040912M1F) are publicly available from the \texttt{WaveformInversionUST} repository of \cite{Ali2024}, and the simulated phantom datasets from \cite{NBPdata,OpenBreastUS2025}.

\bibliographystyle{siamplain}
\bibliography{porter_refs}

\end{document}